\documentclass[11pt,reqno,a4paper]{amsart}
\usepackage[utf8]{inputenc}
\usepackage{amsmath,amssymb,mathtools,physics,xparse}
\usepackage{lmodern}
\usepackage[foot]{amsaddr}
\usepackage{fullpage,microtype}
\usepackage{xcolor,graphicx,tikz}
\usetikzlibrary{arrows.meta,calc}
\usepackage[numbers]{natbib}
\usepackage[hypertexnames=false,hidelinks]{hyperref}
\definecolor{cellblue}{HTML}{205A89}
\definecolor{cellgold}{HTML}{A14C12}
\definecolor{cellgreen}{HTML}{006453}
\allowdisplaybreaks
\numberwithin{equation}{section}
\newcommand{\R}{\mathbb{R}}
\renewcommand{\L}{\mathcal{L}}
\newcommand{\C}{\mathcal{C}}
\newcommand{\N}{\mathcal{N}}
\renewcommand{\H}{\mathcal{H}}
\NewDocumentCommand{\eps}{ o }{
  \ensuremath{
    \varepsilon
    \IfValueT{#1}{_{#1}}
  }
}

\newcommand{\X}{\mathcal{X}}
\newcommand{\Y}{\mathcal{Y}}
\newcommand{\K}{\mathcal{K}}

\newcommand{\f}{f_{\mathrm{cor}}}
\newcommand{\dist}{\mathrm{dist}}
\newcommand{\diam}{\mathrm{diam}}
\newcommand{\Id}{\mathrm{Id}}

\newtheoremstyle{result}{7pt}{7pt}{\itshape}{}{\bfseries}{.}{.5em}
  {\thmname{#1}\thmnumber{ #2}\thmnote{. \normalfont\itshape #3}}
\newtheoremstyle{statement}{7pt}{7pt}{}{}{\bfseries}{.}{.5em}
  {\thmname{#1}\thmnumber{ #2}\thmnote{. \normalfont\itshape #3}}
\theoremstyle{result}
\newtheorem{thm}{Theorem}[section]
\newtheorem{prop}[thm]{Proposition}
\newtheorem{lemma}[thm]{Lemma}
\newtheorem{cor}[thm]{Corollary}
\theoremstyle{statement}
\newtheorem{defn}[thm]{Definition}
\newtheorem{example}[thm]{Example}
\newtheorem*{example*}{Example}
\newtheorem{rmk}[thm]{Remark}

\newcommand{\setendmark}[2]{%
  \AddToHook{env/#1/begin}{\renewcommand{\qedsymbol}{\ensuremath{#2}}\pushQED{\qed}}%
  \AddToHook{env/#1/end}{\popQED}}
\setendmark{rmk}{\triangle}
\setendmark{example}{\lozenge}
\setendmark{example*}{\lozenge}

\begin{document}

\title{Cost and Domain Conditions for Regularity in Semi-Discrete Optimal Transport}
\date{\today}

\author{Th\'eo Lavier$^*$}
\address[*]{Laboratoire IMATH, Université de Toulon, Toulon, France}
\email{theo.lavier@univ-tln.fr}
\thanks{\textbf{Acknowledgements.}
The author thanks Liam Llamazares-Elias, Charlie Egan, and David Bourne for discussions and suggestions during this work.}



\begin{abstract}
    Semi-discrete optimal transport has developed rapidly in the past few years and become a key tool in fluid dynamics and subjects such as meteorology.
    A central question is when the Kantorovich functional, the dual functional of the problem, is twice differentiable with respect to the weights and positions of the atoms of the target measure.
    Kitagawa, M\'erigot and Thibert prove regularity in the weights under Loeper's condition on the cost and the $c$-convexity of the domain.
    De Gournay, Kahn and Lebrat prove regularity in both the weights and the positions under estimates on thin neighbourhoods of the cell boundaries, which we call the dGKL conditions, and remark that these conditions follow from the hypotheses of Kitagawa, M\'erigot and Thibert.
    We prove this remark.
    We then give a second derivative test for joint regularity in the weights and positions.
    Under Loeper's condition this test allows domains with piecewise $\C^2$ boundary that are not $c$-convex.
    The compressible semi-geostrophic cost on a box provides an example.
\end{abstract}

\maketitle


\section{Introduction}\label{sec:intro}

When considering problems utilizing semi-discrete optimal transport, whether for numerics or analysis, understanding the differentiability of the Kantorovich functional is key. 
While working on the compressible semi-geostrophic equations, a system of equations used in meteorology to describe frontogenesis, we encountered a cost and a domain for which the usual convexity assumption fails.
A box is a natural source domain for the compressible semi-geostrophic equations.
Yet for the cost in this model a rectangular box fails to be convex in the sense of Definition~\ref{def:cconvex}.
In suitable coordinates the box lies between two paraboloids.
Thus the usual cost charts do not meet the convexity hypothesis of Kitagawa, M\'erigot and Thibert \cite{Kitagawa:2019}.
A direct computation for the box is available in \cite{Lavier:2025} and resolved this issue.
This leads to a natural question.

What feature of the box makes that computation work?
A surface separating two cells can touch a horizontal side of the box.
At such a point it curves away from the side in two independent directions.
We show that this local property suffices for the estimates near the contact.
The same argument applies when two surfaces separating cells touch each other.

\subsection*{Setting}
Let $d\geq2$, let $\Omega\subseteq\R^d$ be open, and let $\X\subset\Omega$ be compact, connected and equal to the closure of its interior.
Let $\Y\subseteq\R^d$ be open, and let $c\in\C^2(\Omega\times\Y)$ be a cost.
We define the cost on $\Omega$ because bisectors (see \S~\ref{sec:bisectors}) and their neighbourhoods may extend beyond $\X$.

The source is an absolutely continuous probability measure $\mu$ on $\X$.
We also write $\mu$ for its density, so $\dd\mu(\vb{x})=\mu(\vb{x})\,\dd\vb{x}$.
The target is the discrete probability measure $\nu=\sum_{i=1}^Nm^i\delta_{\vb{z}^i}$, with masses $m^i>0$ summing to one, carried by $N\geq2$ distinct points of $\Y$, the \emph{seeds},
\[
    \vb{z}=(\vb{z}^1,\dots,\vb{z}^N)\in D^N:=\qty{\vb{z}\in\Y^N: \vb{z}^i\neq\vb{z}^j\text{ whenever } i\neq j}.
\]

In semi-discrete optimal transport \cite{Merigot:2020}, the optimal map sends almost every source point $\vb{x}$ to the seed that minimises $c(\vb{x},\vb{z}^i)-w^i$, where the \emph{weights} $\vb*{w}=(w^1,\dots,w^N)^T\in\R^N$ are the unknowns of the dual problem \ref{eq:kantorovich}.
Up to a set of measure zero the points sent to $\vb{z}^i$ form the \emph{Laguerre cell}
\begin{equation}\label{eq:laguerre}
    L^i_c(\vb*{w},\vb{z}):=\qty{\vb{x}\in\X:c(\vb{x},\vb{z}^i)-w^i\leq c(\vb{x},\vb{z}^j)-w^j\text{ for all } j\in\qty{1,\dots,N}}.
\end{equation}
The weights are chosen so that $\mu\qty(L^i_c(\vb*{w},\vb{z}))=m^i$ for every $i$.

We assume that the cost is \emph{twisted}, that is,
\begin{equation}\tag{Twist}\label{eq:twist}
    \text{for each } \vb{x}\in\Omega, \text{ the map }\vb{y}\mapsto\nabla_{\vb{x}}c(\vb{x},\vb{y})\text{ is injective on } \Y.
\end{equation}
By the implicit function theorem, being twisted ensures that two cells overlap only on a set of measure zero \cite[Section~1.2]{Kitagawa:2019}.

The weights are found by maximising the \emph{Kantorovich functional}
\begin{equation}\label{eq:kantorovich}
    \K(\vb*{w},\vb{z}):=\int_{\X}\min_{1\leq i\leq N}\qty(c(\vb{x},\vb{z}^i)-w^i)\dd\mu(\vb{x})+\sum_{i=1}^N w^im^i,
\end{equation}
which is concave in $\vb*{w}$ and whose maximum is the optimal transport cost \cite{Merigot:2020}.
Since the cells overlap only on a $\mu$-null set, its first derivatives are
\[
    \pdv{\K}{w^i}=m^i-\mu\qty(L^i_c(\vb*{w},\vb{z})),\qquad
    \nabla_{\vb{z}^i}\K=\int_{L^i_c(\vb*{w},\vb{z})}\nabla_{\vb{y}}c(\vb{x},\vb{z}^i)\dd\mu(\vb{x}).
\]
Thus the weights maximise $\K$ exactly when every cell has its prescribed mass.
The functional is $\C^2$ if the cell integrals above are $\C^1$ in the weights and seeds.

\begin{example*}[The quadratic cost]
    For the quadratic cost $c(\vb{x},\vb{y})=\tfrac12\norm{\vb{x}-\vb{y}}^2$, each inequality in the cell definition~\ref{eq:laguerre} is affine in $\vb{x}$, so each cell is the intersection of $\X$ with a convex polyhedron.
\end{example*}

\subsection*{The geometric question}
For fixed seeds, Kitagawa, M\'erigot and Thibert \cite{Kitagawa:2019} prove $\C^{2,\alpha}$ regularity in the weights for H\"older densities and positive cell masses under Loeper's condition and $c$-convexity of $\X$.
De Gournay, Kahn and Lebrat \cite{deGournay:2019} also allow the seeds to move.
Their hypotheses include bounds on the overlap of thin neighbourhoods of bisectors.
A bisector is the whole surface on which two weighted costs agree.
Only part of it may be a common face of the cells.
Figure~\ref{fig:cells} illustrates the distinction.

The main estimate bounds the volume of the overlap inside $\X$ by a constant times the product of the two widths.
It must hold for two bisectors with a common seed and also for a bisector and $\partial\X$.
We call the localised conditions in Definition~\ref{def:dgkl} the dGKL conditions.
Our aim is to check them from the cost and the geometry of the domain.

Kitagawa, M\'erigot and Thibert give a one-dimensional example in which the Kantorovich functional fails to be twice differentiable when a cell shrinks to a point \cite[Remark~4.2]{Kitagawa:2019}.
Throughout, we fix $(\vb*{w},\vb{z})\in\R^N\times D^N$ and $m_0>0$ such that
\begin{equation}\label{eq:volume}
    \L^d\qty(L^i_c(\vb*{w},\vb{z}))\geq m_0\qquad\text{for all } i\in\qty{1,\dots,N}.
\end{equation}
The configuration need not be optimal, so the cells need not have their prescribed masses.

For a three-dimensional box we can study each of its six closed sides separately.
More generally, we allow the boundary to be a finite union of compact pieces, each lying on a $\C^2$ surface.
At an edge we use the surface of each adjoining piece in turn.

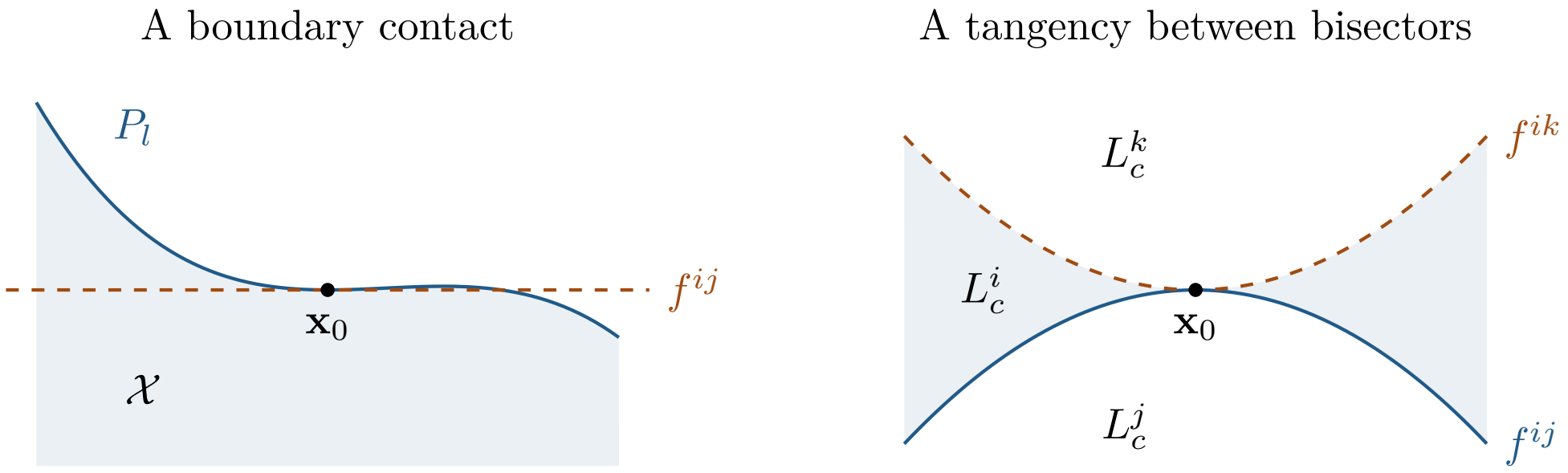
\begin{figure}[htbp]
\centering
\begin{tikzpicture}[font=\small]
    \begin{scope}
        \node at (0,2.15) {A boundary contact};
        \fill[cellblue!9] (-2.4,-1.45)--(-2.4,1.54)
          -- plot[domain=-2.4:2.4,samples=75] (\x,{.10*\x*\x*(1-.7*\x)}) -- (2.4,-1.45)--cycle;
        \draw[thick,cellblue] plot[domain=-2.4:2.4,samples=75] (\x,{.10*\x*\x*(1-.7*\x)});
        \node[cellblue] at (-1.6,1.34) {$P_l$};
        \node at (-1.52,-.82) {$\X$};
        \draw[cellgold,thick,dashed] (-2.65,0)--(2.65,0) node[right] {$f^{ij}$};
        \fill (0,0) circle(1.65pt) node[below=2pt] {$\vb{x}_0$};
    \end{scope}
    \begin{scope}[xshift=7.15cm]
        \node at (0,2.15) {A tangency between bisectors};
        \fill[cellblue!9] plot[domain=-2.4:2.4,samples=75] (\x,{.22*\x*\x})
            -- plot[domain=2.4:-2.4,samples=75] (\x,{-.22*\x*\x}) -- cycle;
        \draw[cellblue,thick] plot[domain=-2.4:2.4,samples=75] (\x,{-.22*\x*\x}) node[right] {$f^{ij}$};
        \draw[cellgold,thick,dashed] plot[domain=-2.4:2.4,samples=75] (\x,{.22*\x*\x}) node[right] {$f^{ik}$};
        \fill (0,0) circle(1.65pt) node[below=2pt] {$\vb{x}_0$};
        \node at (-1.75,0) {$L^i_c$};
        \node at (-.58,1.12) {$L^k_c$};
        \node at (-.58,-1.12) {$L^j_c$};
    \end{scope}
\end{tikzpicture}
\caption{The same test applies to both configurations.
On the left we restrict $u^{ij}$ to the surface containing $P_l$.
On the right we restrict $u^{ik}$ to $f^{ij}$.
A plane section shows the contact, but the test uses all tangent directions.}
\label{fig:contacts}
\end{figure}

Where two surfaces cross we can take their defining functions as coordinates.
Where they are tangent we need to know how quickly they separate.
Figure~\ref{fig:contacts} shows the two cases to which we apply the same test.
\begin{itemize}
    \item At the boundary, restrict the cost difference defining the bisector to the surface containing the boundary piece.
    \item Where two bisectors with a common seed are tangent, restrict the cost difference defining one to the other.
\end{itemize}

In both cases the restriction has a critical point.
We call it \emph{admissible} if the restricted Hessian has at least two positive eigenvalues or at least two negative eigenvalues.

A bisector \emph{splits} $\X$ if each of its two seeds is strictly preferred to the other somewhere in $\X$.
Condition \textup{NC} requires admissibility at every contact of any splitting bisector with the boundary.
This can be checked once for the cost and domain.
For the chosen weights and seeds we also test all tangencies between bisectors in $\X$.

\begin{thm}[Admissible contacts]\label{thm:dgklnc}
    Let $c\in\C^2(\Omega\times\Y)$ satisfy \ref{eq:twist}, let $\partial\X$ be piecewise $\C^2$, let $(c,\X)$ satisfy \textup{NC}, and let $(\vb*{w},\vb{z})$ satisfy the volume bound~\ref{eq:volume}.
    Assume that every tangency of $(\vb*{w},\vb{z})$ in $\X$ is admissible.
    Then the dGKL conditions hold at $(\vb*{w},\vb{z})$.
\end{thm}

The reason for the threshold of two is already visible in a quadratic example.
The interval $x_1^2\leq h$ has length $2\sqrt h$, while the disc $x_1^2+x_2^2\leq h$ has area $\pi h$.
More generally, the area of the part of the surface where the cost difference lies between $t$ and $t+h$ is at most $Ch$ near an admissible critical point.
Lemma~\ref{lem:local} turns this area bound into the required volume estimate.

Loeper's condition rules out tangencies between bisectors for configurations with positive cell volumes.
The reversed strict Ma--Trudinger--Wang condition makes every such tangency definite.
In dimension at least three this suffices for admissibility.
Section~\ref{sec:mtw} gives the precise definitions.

\begin{cor}[Two conditions on the cost]\label{cor:admissible}
    Let $c\in\C^2(\Omega\times\Y)$ satisfy \ref{eq:twist}, let $\partial\X$ be piecewise $\C^2$, and let $(\vb*{w},\vb{z})$ satisfy the volume bound~\ref{eq:volume}.
    The dGKL conditions hold at $(\vb*{w},\vb{z})$ in each of the following cases.
    \begin{enumerate}
        \item[a.] The cost $c$ satisfies Loeper's condition and $(c,\X)$ satisfies \textup{NC}.
        This includes $c$-convex domains by part~2 of Corollary~\ref{cor:exclude}.
        \item[b.] The dimension is at least three, $c$ is an MTW cost satisfying the reversed condition \textup{A3}, and $(c,\X)$ satisfies \textup{NC}.
    \end{enumerate}
\end{cor}

Under Loeper's condition, NC is strictly weaker than $c$-convexity among domains with piecewise $\C^2$ boundary.
Example~\ref{ex:box} gives the strict inclusion.
Example~\ref{ex:ball} illustrates the second case of Corollary~\ref{cor:admissible}.

\subsection*{Domains with no boundary smoothness assumption}
De Gournay, Kahn and Lebrat \cite[Remark~1]{deGournay:2019} observe that their estimates should follow from the geometric hypotheses of Kitagawa, M\'erigot and Thibert.
For $c$-convex domains a separate argument gives the localised estimates even when no smooth pieces of the boundary are available.

\begin{thm}[Convexity in charts]\label{thm:main}
    Let $c\in\C^2(\Omega\times\Y)$ satisfy \ref{eq:twist} and Loeper's condition, let $\X$ be $c$-convex, and let $(\vb*{w},\vb{z})$ satisfy the volume bound~\ref{eq:volume}.
    Then the dGKL conditions hold at $(\vb*{w},\vb{z})$.
\end{thm}

For the quadratic cost on $\R^d$ this recovers the geometric conclusion of \cite[Proposition~2]{deGournay:2019} on every compact convex domain.

Both geometric results give the following conclusion.

\begin{cor}[Joint regularity]\label{cor:c2}
    Assume the hypotheses of Theorem~\ref{thm:dgklnc}, Corollary~\ref{cor:admissible} or Theorem~\ref{thm:main}.
    Suppose that $\X$ has Lipschitz boundary and that the source density $\mu$ is continuous on $\mathrm{int}\,\X$ and belongs to $W^{1,1}\cap L^\infty$ there.
    The boundary assumption is automatic in Theorem~\ref{thm:main}.
    Then $\K$ is of class $\C^2$ in the weights and the seeds on a neighbourhood of $(\vb*{w},\vb{z})$.
\end{cor}

\subsection*{Sharpness}
The test at the boundary is sharp if we use only the numbers of positive, negative and zero eigenvalues.
Each excluded signature occurs in an example where the estimates fail.
Example~\ref{ex:quartic} shows why the same signature can give different answers at two contacts.

\begin{thm}[Sharpness]\label{thm:sharp}
    For the quadratic cost and the uniform measure, fix any dimension $d\geq2$ and any signature in $d-1$ variables with at most one positive and at most one negative eigenvalue.
    One can choose a domain with piecewise $\C^2$ boundary and two weighted seeds so that both cells have positive volume, a contact has this signature and the dGKL conditions fail.
    In these examples the weight Hessian of $\K$ has the following behaviour.
    \begin{itemize}
        \item At rank zero it does not exist.
        \item At rank one it is continuous and fails to be H\"older continuous for every exponent above $\tfrac12$.
        \item At rank two it is continuous and fails to be Lipschitz.
    \end{itemize}

    For tangencies between bisectors, let $d=2$ and let $c$ be an MTW cost.
    If \textup{A3w} fails at some point of $\X\times\Y$, then some configuration of three seeds with positive cell volumes violates \ref{eq:3a}.
\end{thm}

Thus in dimension two, \textup{A3w} is necessary if we require the estimates for every configuration with positive cell volumes.
In dimensions three and higher Corollary~\ref{cor:admissible} and Example~\ref{ex:ball} show that this necessity disappears.
For transport between smooth positive densities the corresponding necessity for continuity of optimal maps holds in every dimension under the hypotheses of \cite{Loeper:2009}.

\subsection*{Outline}
Sections~\ref{sec:prelim} and~\ref{sec:local} give the Hessian test and derive the dGKL estimates.
Section~\ref{sec:cost} identifies costs for which only the boundary test remains.
Section~\ref{sec:classical} treats $c$-convex domains under Loeper's condition without assuming boundary smoothness.
Section~\ref{sec:regularity} proves joint regularity in the weights and seeds without using the product bound~\ref{eq:3a}.
Section~\ref{sec:sharp} shows when this bound can fail and what that means for the weight Hessian.

\section{Bisectors and admissible contacts}\label{sec:prelim}
The estimates in Definition~\ref{def:dgkl} involve the full bisectors, even where they extend beyond the faces of the cells.
We first explain the distinction.
We then show how the index $0$ lets us describe both kinds of contact in Definition~\ref{def:nc}.

\subsection{Notation}\label{sec:notation}

We write $\langle\cdot,\cdot\rangle$ and $\norm{\cdot}$ for the Euclidean inner product and norm, $\L^d$ for Lebesgue measure on $\R^d$, and $\H^s$ for $s$-dimensional Hausdorff measure, normalised as in \cite{EvansGariepy:2015}, so that $\H^d=\L^d$ on $\R^d$ \cite[Theorem~2.5]{EvansGariepy:2015}.
If a map $h$ is Lipschitz on a set $A\subseteq\R^d$, we write $L_h$ for a Lipschitz constant of $h$ on $A$, and then
\[
    \H^s\qty(h(A))\leq L_h^s\,\H^s(A)\qquad\text{for }s\geq0.
\]
This is \cite[Theorem~2.8(i)]{EvansGariepy:2015}, applied to an extension of $h$ to $\R^d$ with the same Lipschitz constant, which exists by the remark after \cite[Theorem~3.1]{EvansGariepy:2015}.
For $A\subset\R^d$ and $\eps>0$,
\[
    \N_{\eps}(A):=\qty{\vb{x}\in\R^d:\dist(\vb{x},A)\leq\eps}.
\]

\subsection{Bisectors}\label{sec:bisectors}
For $\vb{y}\neq\vb{z}$ in $\Y$ we write
\[
    u_{\vb{y}\vb{z}}:= c(\cdot,\vb{y})-c(\cdot,\vb{z})
\]
for the cost difference on $\Omega$.
For two seeds we write
\[
    u^{ij}:= u_{\vb{z}^i\vb{z}^j}-(w^i-w^j)=c(\cdot,\vb{z}^i)-w^i-c(\cdot,\vb{z}^j)+w^j
\]
for the weighted cost difference, and $S^{ij}:=\qty{\vb{x}\in\Omega:u^{ij}(\vb{x})\leq0}$.
The set $S^{ij}$ consists of the points where seed $i$ costs no more than seed $j$.
Thus the cell in equation~\ref{eq:laguerre} is
\[
    L^i_c=\X\cap\bigcap_{j\neq i}S^{ij}.
\]
Two cells $L^i_c$ and $L^j_c$ can only meet on the \emph{bisector}
\[
    f^{ij}:=\qty{\vb{x}\in\Omega : u^{ij}(\vb{x})=0},
\]
the set of points that are equally cheap to send to either seed once the weights are taken into account.
For the quadratic cost with equal weights, $f^{ij}$ is the perpendicular bisector of the segment from $\vb{z}^i$ to $\vb{z}^j$, hence the naming.
In general it still separates the points that prefer $\vb{z}^i$ from those that prefer $\vb{z}^j$.

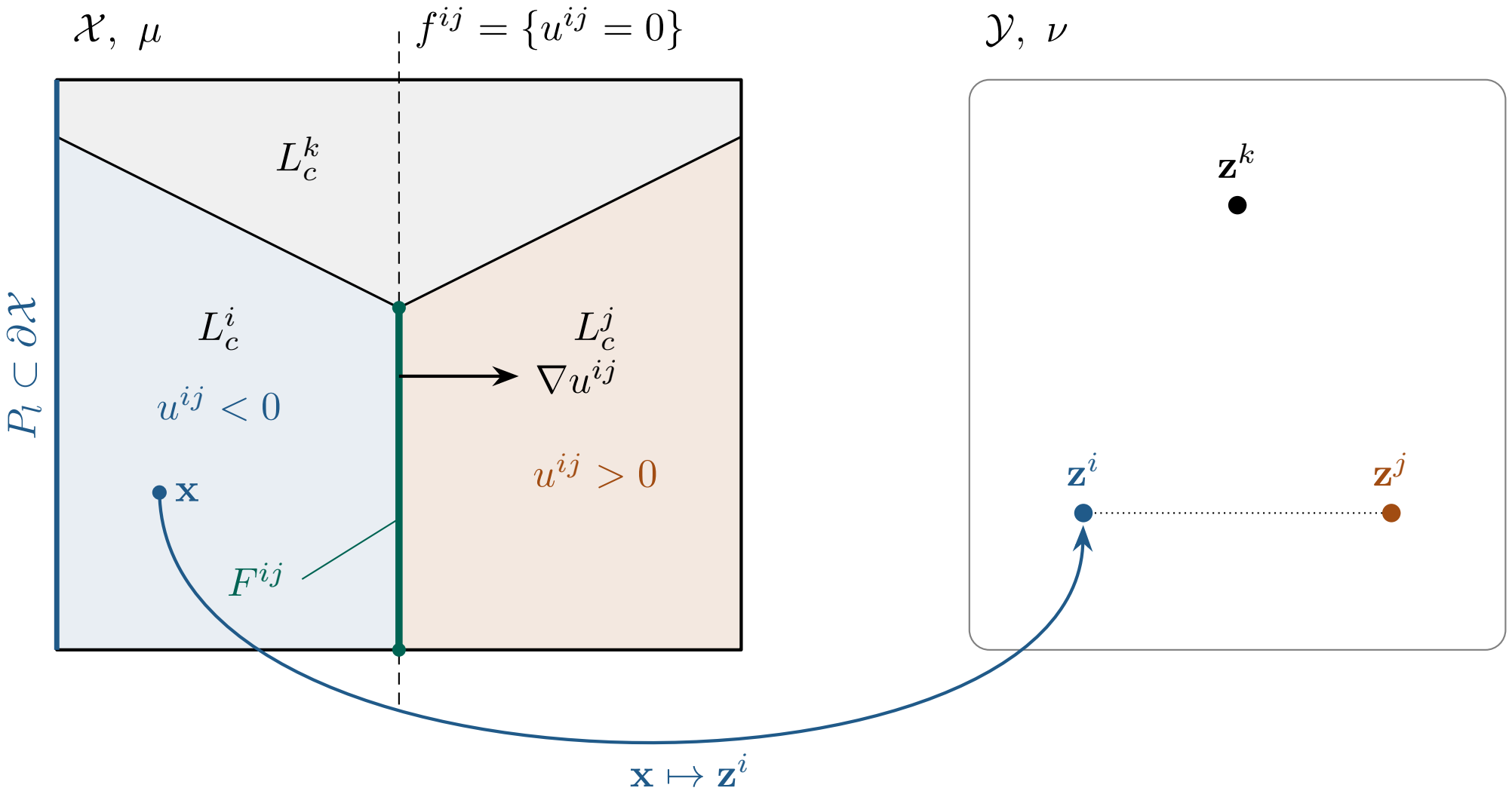
\begin{figure}[htbp]
\centering
\begin{tikzpicture}[>=Stealth,font=\small,line join=round]
    \coordinate (A) at (3,0);
    \coordinate (B) at (3,3);
    \fill[cellblue!10] (0,0)--(A)--(B)--(0,4.5)--cycle;
    \fill[cellgold!13] (A)--(6,0)--(6,4.5)--(B)--cycle;
    \fill[black!6] (0,4.5)--(B)--(6,4.5)--(6,5)--(0,5)--cycle;
    \draw[thick] (0,0) rectangle (6,5);
    \draw[semithick] (0,4.5)--(B)--(6,4.5);
    \draw[densely dashed] (3,-.48)--(3,5.45) node[right] {$f^{ij}=\{u^{ij}=0\}$};
    \draw[line width=1.8pt,cellgreen] (A)--(B);
    \fill[cellgreen] (B) circle(1.7pt) (A) circle(1.7pt);
    \draw[->,thick] (3,2.4)--(4.05,2.4) node[right] {$\nabla u^{ij}$};
    \draw[cellgreen] (3,1.15)--(2.15,.62) node[left] {$F^{ij}$};
    \draw[line width=1.3pt,cellblue] (0,0)--(0,5);
    \node[rotate=90,above,cellblue] at (0,2.5) {$P_l\subset\partial\X$};
    \node at (1.42,2.82) {$L^i_c$};
    \node at (4.72,2.82) {$L^j_c$};
    \node at (2.12,4.31) {$L^k_c$};
    \node[cellblue] at (1.42,2.16) {$u^{ij}<0$};
    \node[cellgold] at (4.72,1.57) {$u^{ij}>0$};
    \node[anchor=west] at (0,5.42) {$\X,\ \mu$};
    \draw[black!50,rounded corners=5pt] (8,0) rectangle (12.7,5);
    \node[anchor=west] at (8,5.42) {$\Y,\ \nu$};
    \draw[thin,densely dotted] (9,1.2)--(11.7,1.2);
    \fill[cellblue] (9,1.2) circle(2.3pt) node[above=3pt] {$\vb{z}^i$};
    \fill[cellgold] (11.7,1.2) circle(2.3pt) node[above=3pt] {$\vb{z}^j$};
    \fill (10.35,3.9) circle(2.3pt) node[above=3pt] {$\vb{z}^k$};
    \fill[cellblue] (.9,1.38) circle(1.8pt) node[right] {$\vb{x}$};
    \draw[->,cellblue,thick,shorten >=3pt] (.9,1.38)
      .. controls (.95,-1.47) and (8.95,-1.47) .. (9,1.2)
      node[pos=.55,below] {$\vb{x}\mapsto\vb{z}^i$};
\end{tikzpicture}
\caption{Three Laguerre cells for the quadratic cost.
The face $F^{ij}$ ends where the three cells meet.
The bisector $f^{ij}$ continues through $L^k_c$ and beyond $\X$.
The gradient points from the side preferred by seed $i$ to the side preferred by seed $j$.
The left edge marks one piece $P_l$ of the boundary.}
\label{fig:cells}
\end{figure}

The \emph{face} shared by cells $i$ and $j$ is
\[
    F^{ij}:=L^i_c\cap L^j_c\subseteq f^{ij}.
\]
Figure~\ref{fig:cells} shows why the inclusion may be strict.

By \ref{eq:twist} the gradient of $u^{ij}$ never vanishes, so when $c$ is $\C^2$ the implicit function theorem makes $f^{ij}$ a $\C^2$ hypersurface.
It is defined on all of $\Omega$, and it usually extends far beyond the two cells.
For the quadratic cost on $\R^d$, $S^{ij}$ is a half-space and $f^{ij}$ is a hyperplane.
Following \cite{deGournay:2019} we also set $f^{i0}:=\partial\X$, so that the boundary of $\X$ plays the role of a bisector with index~$0$, and $S^{i0}:=\X$, so that each cell is the intersection of the sets $S^{ij}$ over all $j\neq i$, including $j=0$.

More generally, for $\vb{y}\neq\vb{z}$ in $\Y$ and $t\in\R$ we call the level set
\[
    f_{\vb{y}\vb{z}}(t):=\qty{\vb{x}\in\Omega : u_{\vb{y}\vb{z}}(\vb{x})=t},
\]
a bisector, so that $f^{ij}=f_{\vb{z}^i\vb{z}^j}(w^i-w^j)$.
These are the bisectors of all configurations at once.
A bisector $f_{\vb{y}\vb{z}}(t)$ \emph{splits} $\X$ if $\X$ contains points where $u_{\vb{y}\vb{z}}<t$ and points where $u_{\vb{y}\vb{z}}>t$.
Otherwise $u_{\vb{y}\vb{z}}$ stays on one side of $t$ on all of $\X$, and the bisector can touch $\X$ but cannot cut it.
Only a splitting bisector can separate two cells of positive volume, since otherwise one of the two cells is contained in the bisector, a set of zero volume.
In particular, every bisector $f^{ij}$ of a configuration satisfying the volume bound~\ref{eq:volume} splits $\X$.

\subsection{The dGKL conditions}\label{sec:dgkl}
The dGKL conditions control how bisectors meet one another and the boundary $f^{i0}=\partial\X$.

\begin{defn}[dGKL conditions]\label{def:dgkl}
    The \emph{dGKL conditions} hold at $(\vb*{w},\vb{z})$ if the following four properties hold.
    \begin{enumerate}
        \item $c\in \C^2(\X\times\Y)$.
        \item There is $\eta>0$ such that for all $i\neq k$ in $\qty{1,\dots,N}$ and all $\vb{x}\in\X\cap f^{ik}$,
        \[
            \norm{\nabla u^{ik}(\vb{x})}\geq\eta.
        \]
        \item For each $i\in\qty{1,\dots,N}$ there are $\eps[0]>0$ and $C>0$ such that for all distinct $j,k\in\qty{0,1,\dots,N}\smallsetminus\qty{i}$ and all $\eps[1],\eps[2]\in(0,\eps[0])$,
        \begin{equation}\tag{3a}\label{eq:3a}
            \L^d\qty(\X\cap\N_{\eps[1]}(f^{ik})\cap\N_{\eps[2]}(f^{ij}))\leq C\eps[1]\eps[2],
        \end{equation}
        \begin{equation}\tag{3b}\label{eq:3b}
            \lim_{\eps\to0}\H^{d-1}\qty(\X\cap f^{ik}\cap\N_{\eps}(f^{ij}))=0.
        \end{equation}
        \item There is $C>0$ such that $\H^{d-1}(\X\cap f^{ij})\leq C$ for all $i\in\qty{1,\dots,N}$ and $j\in\qty{0,\dots,N}\smallsetminus\qty{i}$.
    \end{enumerate}
\end{defn}

\begin{rmk}[Localisation to the source domain]\label{rmk:dgkl}
    As in \cite[Definition~1]{deGournay:2019}, we take distances to the full bisectors.
    In~\ref{eq:3a} and~\ref{eq:3b} we measure the overlap only inside $\X$.
    For example, in $\R^3$ the neighbourhoods of two transverse planes overlap along an entire line and their intersection has infinite volume.
    Section~\ref{sec:regularity} shows directly why the localised estimates suffice.
\end{rmk}

\subsection{One Hessian test on two types of surface}\label{sec:contacts}
Throughout the paper the cost satisfies \ref{eq:twist}.
All surfaces considered below lie in $\Omega$.

\begin{defn}[Boundary pieces]\label{def:pieces}
    The boundary $\partial\X$ is piecewise $\C^2$ if it is the union of finitely many compact pieces $P_l$, each the closure, in a $\C^2$ hypersurface $\Sigma_l\subset\Omega$, of an open subset of $\Sigma_l$.
\end{defn}

For a box the pieces are its six sides, and each $\Sigma_l$ is the plane containing a side.
At an edge of the box we use both planes, one for each side.
This lets us take derivatives at the edge even though the boundary has no unique tangent plane there.

Near a point $\vb{x}_0$ of a $\C^2$ hypersurface $\Sigma$ we use coordinates adapted to $\Sigma$.
After a translation and a rotation, $\vb{x}_0=\vb{0}$ and the tangent plane of $\Sigma$ at $\vb{x}_0$ is $\qty{x_d=0}$.
We write $\vb{x}=(\vb{x}',x_d)$ with $\vb{x}'\in\R^{d-1}$.
Near $\vb{0}$ the hypersurface $\Sigma$ is then the graph $\qty{x_d=\varphi(\vb{x}')}$ of a $\C^2$ function $\varphi$ with $\varphi(\vb{0})=0$ and $\nabla\varphi(\vb{0})=\vb{0}$.
We call these \emph{graph coordinates} around $\vb{x}_0$.

\begin{defn}[Admissibility]\label{def:admissible}
    Let $\Sigma$ be a $\C^2$ hypersurface and $u$ a $\C^2$ function near $\Sigma$.
    A point $\vb{x}_0\in\Sigma$ is a critical point of $u$ on $\Sigma$ if $\nabla u(\vb{x}_0)$ is normal to $\Sigma$, and its restricted Hessian $\nabla^2_\Sigma u(\vb{x}_0)$ is the Hessian of $\vb{x}'\mapsto u(\vb{x}',\varphi(\vb{x}'))$ at $\vb{0}$ in graph coordinates.
    The critical point is admissible if $\nabla^2_\Sigma u(\vb{x}_0)$ has at least two positive eigenvalues or at least two negative eigenvalues.
\end{defn}

When $\nabla u(\vb{x}_0)\neq\vb{0}$, a critical point of $u$ on $\Sigma$ is a point where the level set of $u$ through $\vb{x}_0$ is tangent to $\Sigma$.
Another choice of graph coordinates composes the function $\vb{x}'\mapsto u(\vb{x}',\varphi(\vb{x}'))$ with a $\C^2$ diffeomorphism $\psi$ fixing $\vb{0}$.
The gradient of this function vanishes at $\vb{0}$, so the chain rule turns the restricted Hessian into $D\psi(\vb{0})^T\,\nabla^2_\Sigma u(\vb{x}_0)\,D\psi(\vb{0})$, and by Sylvester's law of inertia the numbers of its positive and negative eigenvalues do not depend on the choice.

We call the critical point \emph{definite}, \emph{non-degenerate} or \emph{degenerate} when $\nabla^2_\Sigma u(\vb{x}_0)$ is, and \emph{indefinite} when it is non-degenerate but not definite.
No critical point is admissible in dimension two, and in dimension three a critical point is admissible exactly when it is definite.
In dimension four and higher, every non-degenerate critical point has at least three non-zero eigenvalues, two of them of the same sign, so it is admissible.

\begin{defn}[Contacts and tangencies]\label{def:contacts}
    A contact point of a bisector $f_{\vb{y}\vb{z}}(t)$ with a piece $P_l$ is a point of $f_{\vb{y}\vb{z}}(t)\cap P_l$ that is a critical point of $u_{\vb{y}\vb{z}}$ on $\Sigma_l$.
    A tangency of $(\vb*{w},\vb{z})$ is a point $\vb{x}_0\in f^{ij}\cap f^{ik}$, for distinct $i,j,k\in\qty{1,\dots,N}$, at which $\nabla u^{ij}$ and $\nabla u^{ik}$ are parallel, that is, a critical point of $u^{ik}$ on $f^{ij}$.
\end{defn}

We call a contact point or a tangency definite, non-degenerate, degenerate, indefinite or admissible when it is so as a critical point.
At a definite contact point the piece lies on one side of the bisector near $\vb{x}_0$ and touches it only there, like a paraboloid touching a plane at its vertex.

We can now read the two hypotheses of Theorem~\ref{thm:dgklnc} directly from the indices in Definition~\ref{def:dgkl}.
By symmetry we may take $k\neq0$, so $f^{ik}$ is the zero set of $u^{ik}$.

\begin{defn}[Condition NC and tangencies between bisectors]\label{def:nc}
    At a point $\vb{x}_0\in\X\cap f^{ik}\cap f^{ij}$ we restrict $u^{ik}$ to the following surface.
    \begin{itemize}
        \item If $j=0$, then $f^{i0}=\partial\X$.
        Use each surface $\Sigma_l$ for which $\vb{x}_0\in P_l$.
        The pair $(c,\X)$ satisfies \textup{NC} if every such critical point is admissible as $f^{ik}$ ranges over all bisectors that split $\X$.
        Here both seeds and their weight difference are arbitrary.
        \item If $j\neq0$, use $f^{ij}$.
        For the given weights and seeds we require every such critical point in $\X$ to be admissible.
    \end{itemize}
\end{defn}

The index $j$ specifies the surface we use.
Two bisectors may themselves be tangent at a point of $\partial\X$.
We test that tangency as well, even if the point lies outside the shared faces.

For the quadratic cost a bisector tangent to a boundary piece at the origin has equation $x_d=0$ in graph coordinates.
Its weighted cost difference is $\lambda x_d$ for some $\lambda\neq0$.
On the piece it becomes $\lambda\varphi(\vb{x}')$, so we can read the test directly from $\nabla^2\varphi(\vb{0})$.
Only tangent planes that split $\X$ enter NC.

The choice of which bisector to use at a tangency does not affect admissibility.
Indeed, write $\nabla u^{ik}=\lambda\nabla u^{ij}$ at the tangency, with $\lambda\neq0$ by \ref{eq:twist}.
On $f^{ij}$ the functions $u^{ik}$ and $u^{ik}-\lambda u^{ij}$ agree.
The latter has zero gradient at the tangency, so differentiating twice along a curve in $f^{ij}$ with initial velocity $\vb*{\xi}$ gives
\begin{equation}\label{eq:tangent-hessian}
    \left\langle\nabla^2_{f^{ij}}u^{ik}\vb*{\xi},\vb*{\xi}\right\rangle
    =\left\langle\qty(\nabla^2 u^{ik}-\lambda\nabla^2 u^{ij})\vb*{\xi},\vb*{\xi}\right\rangle.
\end{equation}
Exchanging $j$ and $k$ multiplies this quadratic form on the common tangent plane by $-1/\lambda$, which preserves admissibility.

\section{From admissible contacts to the dGKL estimates}\label{sec:local}
Theorem~\ref{thm:dgklnc} requires an area estimate and a volume estimate.
Lemma~\ref{lem:slablocal} bounds the area between two levels of a cost difference.
Lemma~\ref{lem:slab} and Corollary~\ref{cor:slab} then give zero area at a single level, as needed for~\ref{eq:3b}.

For~\ref{eq:3a}, Lemma~\ref{lem:local} combines the area bound with the length of a vertical section.
Lemma~\ref{lem:localise} lets us add the resulting volume bounds over a finite cover.

\subsection{Area between two levels}
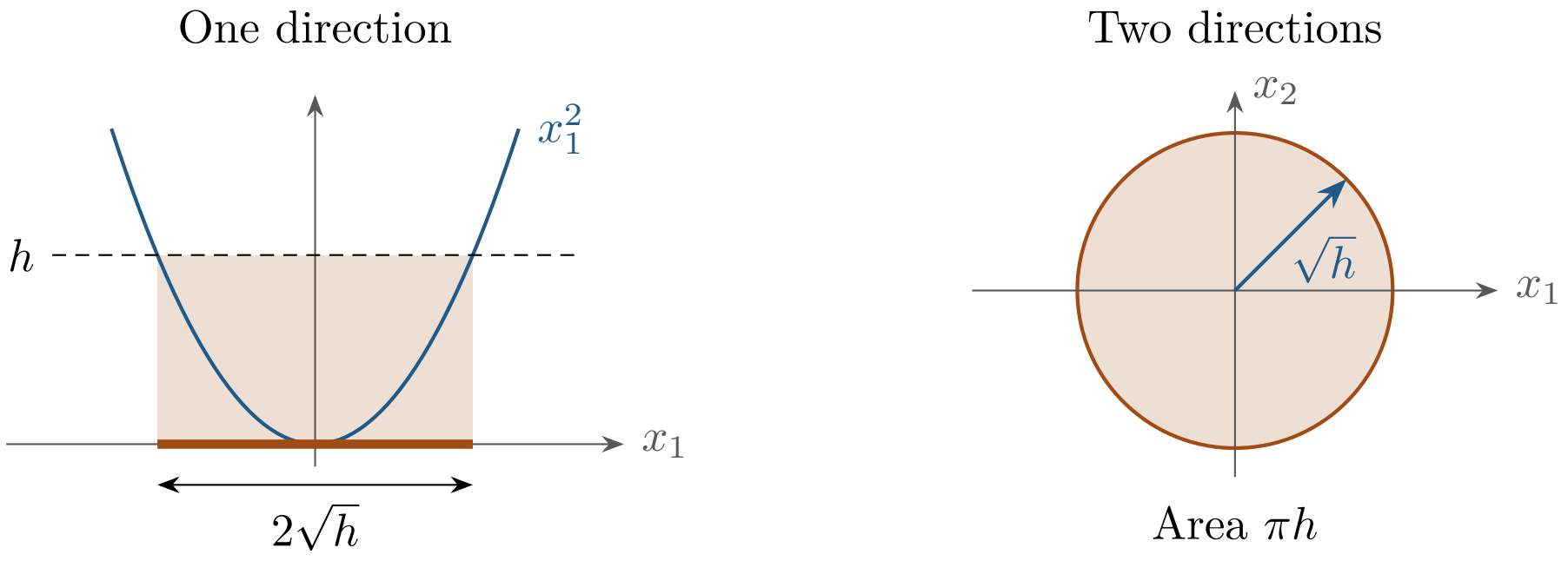
\begin{figure}[htbp]
\centering
\begin{tikzpicture}[font=\small,>=Stealth]
    \begin{scope}[xshift=-.3cm]
        \node at (0,3.18) {One direction};
        \fill[cellgold!18] (-1.2,0) rectangle (1.2,1.44);
        \draw[black!65,->] (-2.35,0)--(2.35,0) node[right] {$x_1$};
        \draw[black!65,->] (0,-.17)--(0,2.66);
        \draw[cellblue,thick] plot[domain=-1.55:1.55,samples=60] (\x,{\x*\x}) node[right] {$x_1^2$};
        \draw[densely dashed] (-2,1.44) node[left] {$h$}--(2,1.44);
        \draw[line width=2pt,cellgold] (-1.2,0)--(1.2,0);
        \draw[<->] (-1.2,-.31)--(1.2,-.31) node[midway,below] {$2\sqrt h$};
    \end{scope}
    \begin{scope}[xshift=6.7cm,yshift=1.17cm]
        \node at (0,2.01) {Two directions};
        \filldraw[cellgold,fill=cellgold!18,thick] (0,0) circle(1.2);
        \draw[black!65,->] (-2,0)--(2,0) node[right] {$x_1$};
        \draw[black!65,->] (0,-1.42)--(0,1.52) node[right] {$x_2$};
        \draw[->,cellblue,thick] (0,0)--(.849,.849) node[midway,below right=-4pt] {$\sqrt h$};
        \node at (0,-1.77) {Area $\pi h$};
    \end{scope}
\end{tikzpicture}
\caption{The sets where $0\leq x_1^2\leq h$ and $0\leq x_1^2+x_2^2\leq h$ have length $2\sqrt h$ and area $\pi h$, respectively.
The extra factor of the radius in polar coordinates gives the linear bound in Lemma~\ref{lem:slablocal}.}
\label{fig:directions}
\end{figure}

The two quadratic examples in Figure~\ref{fig:directions} explain why we look for two eigenvalues of the same sign.

\begin{lemma}[Local area bound]\label{lem:slablocal}
    Let $\Sigma$ be a $\C^2$ hypersurface, $u$ a $\C^2$ function near $\Sigma$, and $\vb{x}_0\in\Sigma$ an admissible critical point of $u$ on $\Sigma$.
    Then $\vb{x}_0$ has an open neighbourhood $U$ in $\Sigma$, and there is $C$, such that for all real $t\leq t'$
    \[
        \H^{d-1}\qty(U\cap\qty{t\leq u\leq t'})\leq C\,(t'-t).
    \]
\end{lemma}
\begin{proof}
    Write $\tilde u(\vb{x}')=u(\vb{x}',\varphi(\vb{x}'))$ in graph coordinates at $\vb{x}_0$.
    By admissibility there is a plane on which $\nabla^2\tilde u(\vb{0})$ is positive or negative definite.
    In the second case replace $u$ by $-u$.
    This leaves the set we measure unchanged since
    \[
        \qty{t\leq u\leq t'}=\qty{-t'\leq -u\leq -t},
    \]
    and the new interval still has length $t'-t$.

    Take the first two axes in this plane and write $\vb{x}'=(\vb{v},\vb{q})$ with $\vb{v}\in\R^2$.
    By continuity, on a small closed cylinder $\norm{\vb{v}}\leq r$, $\norm{\vb{q}}\leq r$ we have $\nabla^2_{\vb{v}\vb{v}}\tilde u\geq\lambda\Id$ for some $\lambda>0$.
    When $d=3$ there are no remaining coordinates $\vb{q}$.

    Fix $\vb{q}$ and choose a minimiser $\bar{\vb{v}}$ of $\tilde u(\cdot,\vb{q})$ on the closed disc.
    On a ray in the disc starting at $\bar{\vb{v}}$ with unit direction $\vb*{\theta}$ set
    \[
        g(s)=\tilde u(\bar{\vb{v}}+s\vb*{\theta},\vb{q}).
    \]
    Ignore rays of zero length.
    On each remaining ray minimality gives $g'(0)\geq0$ and the Hessian bound gives $g''\geq\lambda$.
    Thus $g'(s)\geq\lambda s$.

    If the ray meets the set between the two levels, it does so on an interval $[s_1,s_2]$.
    Its contribution in polar coordinates is bounded by
    \[
        \int_{s_1}^{s_2}s\,\dd s
        \leq\frac{g(s_2)-g(s_1)}{\lambda}
        \leq\frac{t'-t}{\lambda}.
    \]
    Integrating over the directions gives an area at most $2\pi(t'-t)/\lambda$ in each disc.
    Integrate over the remaining coordinates, if any, and use the Lipschitz bound of Section~\ref{sec:notation} for the graph map.
    This proves the claim on the image of the open cylinder.
\end{proof}

\begin{lemma}[Area on a compact set]\label{lem:slab}
    Let $F$ be a compact subset of a $\C^2$ hypersurface $\Sigma$, let $u$ be a $\C^2$ function near $\Sigma$, and let $I\subset\R$ be a compact interval.
    If every critical point of $u$ on $\Sigma$ that lies in $F$, and at which $u$ takes a value in $I$, is admissible, then there is $C$ such that for all $t\leq t'$ in $I$
    \[
        \H^{d-1}\qty(F\cap\qty{t\leq u\leq t'})\leq C\,(t'-t).
    \]
\end{lemma}
\begin{proof}
    The idea is to cover $F\cap u^{-1}(I)$ by finitely many small sets, bound the area on each, and add the bounds.
    Near a critical point we use Lemma~\ref{lem:slablocal}.
    Away from the critical points, $u$ can serve as a coordinate.

    \emph{Near the critical points.}
    The critical points of $u$ on $\Sigma$ are the points where the component of $\nabla u$ tangent to $\Sigma$ vanishes, so they form a closed subset of $\Sigma$.
    Those in the compact set $F\cap u^{-1}(I)$ therefore form a compact set, and each of them is admissible.
    Lemma~\ref{lem:slablocal} gives each of them an open neighbourhood in $\Sigma$ on which the area of $\qty{t\leq u\leq t'}$ is at most a constant times $t'-t$, and finitely many of these neighbourhoods, say $U_1,\dots,U_n$, cover the compact set, with $n=0$ if it is empty.

    \emph{Away from the critical points.}
    The set $\qty(F\cap u^{-1}(I))\smallsetminus(U_1\cup\dots\cup U_n)$ is compact, and it contains no critical point of $u$ on $\Sigma$.
    So at each of its points the restriction of $u$ to $\Sigma$ has non-zero gradient.
    By the inverse function theorem, each such point has a neighbourhood $V$ in $\Sigma$ with $\C^1$ bi-Lipschitz coordinates $(\zeta_1,\dots,\zeta_{d-1})$, in which $u=\zeta_1$ and $\abs{\zeta_2},\dots,\abs{\zeta_{d-1}}<1$.
    In these coordinates $V\cap\qty{t\leq u\leq t'}$ lies in $[t,t']\times(-1,1)^{d-2}$, of measure $2^{d-2}(t'-t)$.
    Finitely many such sets $V$ cover the compact set.

    So $F\cap\qty{t\leq u\leq t'}$ is covered by finitely many sets, namely the sets $U_k$ around the critical points and finitely many sets $V$ away from them.
    On each of them its area is at most a constant times $t'-t$.
    Adding these finitely many bounds proves the lemma.
\end{proof}

\begin{cor}[Area on the boundary]\label{cor:slab}
    Let $\partial\X$ be piecewise $\C^2$, let $(c,\X)$ satisfy \textup{NC}, let $\vb{y}\neq\vb{z}$ in $\Y$, and let $I$ be a compact interval such that $f_{\vb{y}\vb{z}}(t)$ splits $\X$ for every $t\in I$.
    Then there is $C$ such that for all $t\leq t'$ in $I$
    \[
        \H^{d-1}\qty(\partial\X\cap\qty{t\leq u_{\vb{y}\vb{z}}\leq t'})\leq C\,(t'-t).
    \]
    In particular $\partial\X\cap f_{\vb{y}\vb{z}}(t)$ has zero area for every splitting bisector.
\end{cor}
\begin{proof}
    Apply Lemma~\ref{lem:slab} to each piece $F=P_l$, as a subset of $\Sigma_l$, with $u=u_{\vb{y}\vb{z}}$.
    A critical point of $u_{\vb{y}\vb{z}}$ on $\Sigma_l$ that lies in $P_l$, with value $t\in I$, is a contact point of the splitting bisector $f_{\vb{y}\vb{z}}(t)$ with $P_l$, so \textup{NC} supplies the hypothesis of the lemma.
    Adding the bounds over the finitely many pieces gives the estimate.
    For the last claim take $I=\qty{t}$ and $t'=t$.
\end{proof}

\subsection{Volume of the overlap}
For the next estimate we take $\Sigma$ to be either the surface containing a boundary piece or a second bisector.
At a contact the vertical length is bounded by the smaller of the two widths, up to a constant.
The preceding area estimate bounds the projection by a constant times their sum.

\begin{lemma}[Local overlap bound]\label{lem:local}
    Let $\Sigma$ be a $\C^2$ hypersurface, $\vb{x}_0\in\Sigma$, and $u$ a $\C^2$ function near $\vb{x}_0$ with $\nabla u(\vb{x}_0)\neq\vb{0}$, and set $t:= u(\vb{x}_0)$.
    Assume that the level set $\qty{u=t}$ crosses $\Sigma$ at $\vb{x}_0$, that is, $\nabla u(\vb{x}_0)$ is not normal to $\Sigma$, or that $\vb{x}_0$ is an admissible critical point of $u$ on $\Sigma$.
    Then $\vb{x}_0$ has an open neighbourhood $U$, and there are $C,b_0>0$, such that for all $a>0$ and $b\in(0,b_0)$
    \[
        \L^d\qty(U\cap\qty{\abs{u-t}\leq a}\cap\N_b(\Sigma))\leq C\,ab.
    \]
\end{lemma}
\begin{proof}
    Use graph coordinates around $\vb{x}_0$, so that $\vb{x}_0=\vb{0}$ and, in an open set $V\ni\vb{0}$ inside the domain of $u$, the hypersurface $\Sigma$ coincides with the graph $\qty{x_d=\varphi(\vb{x}')}$.
    Take $U=B'\times(-\ell,\ell)$ with closure in $V$, where $B'\subset\R^{d-1}$ is a ball about $\vb{0}$ so small that $\norm{\nabla\varphi}\leq1$ near $B'$ and $\abs{\varphi}<\ell$ on $B'$.
    Take $b_0$ smaller than the distance from $U$ to the complement of $V$.
    Points of $\Sigma$ within distance $b<b_0$ of $U$ then lie in $V$, hence on the graph of $\varphi$.
    So, for $b_0$ small, every point of $U\cap\N_b(\Sigma)$ satisfies $\abs{x_d-\varphi(\vb{x}')}\leq2b$.
    There are two cases.

    \emph{The level set crosses $\Sigma$.}
    Then $\nabla u(\vb{0})$ has a non-zero $\vb{x}'$-component, and after a rotation of the coordinates $\vb{x}'$ this component points along $x_1$.
    The map
    \[
        \vb{x}\longmapsto\qty(u(\vb{x}),\ x_2,\dots,x_{d-1},\ x_d-\varphi(\vb{x}'))
    \]
    has invertible derivative at $\vb{0}$, so after shrinking $U$ it is a $\C^1$ bi-Lipschitz change of coordinates on $U$.
    In the new coordinates the set in the lemma lies in the product of $[t-a,t+a]$, a fixed bounded box in $\R^{d-2}$, and $[-2b,2b]$, whose volume is a constant times $ab$.
    The estimate follows because a bi-Lipschitz map changes volumes by a bounded factor.

    \emph{The level set touches $\Sigma$.}
    Then $\nabla u(\vb{0})$ is vertical, and $\vb{0}$ is an admissible critical point of $u$ on $\Sigma$, so $d\geq3$.
    After shrinking $\ell$, and then $B'$, we may assume that $\abs{\partial_{x_d}u}\geq\tfrac12\norm{\nabla u(\vb{0})}$ on $U$.
    Let $L_u$ be the maximum of $\norm{\nabla u}$ over the closure of $U$, so that $u$ is $L_u$-Lipschitz on the convex set $U$.
    Fix $\vb{x}'\in B'$.
    The $x_d\in(-\ell,\ell)$ with $\abs{u(\vb{x}',x_d)-t}\leq a$ form an interval of length at most $4a/\norm{\nabla u(\vb{0})}$, and those with $\abs{x_d-\varphi(\vb{x}')}\leq2b$ form an interval of length at most $4b$.
    If some $x_d$ satisfies both conditions, then
    \[
        \abs{u\qty(\vb{x}',\varphi(\vb{x}'))-t}\leq a+2L_ub.
    \]

    The left-hand side involves only the restriction of $u$ to $\Sigma$.
    By Lemma~\ref{lem:slablocal}, after shrinking $B'$ there is $C'$ such that the part of $\Sigma$ above $B'$ where $u$ stays within $a+2L_ub$ of $t$ has area at most $2C'(a+2L_ub)$.
    Projecting vertically does not increase area, so the set of $\vb{x}'\in B'$ satisfying the last inequality has measure at most $2C'(a+2L_ub)$.
    Therefore
    \[
        \begin{aligned}
        \L^d\qty(U\cap\qty{\abs{u-t}\leq a}\cap\N_b(\Sigma))
        &\leq\min\qty(\frac{4a}{\norm{\nabla u(\vb{0})}},4b)\cdot2C'(a+2L_ub)\\
        &\leq8C'\qty(1+\frac{2L_u}{\norm{\nabla u(\vb{0})}})ab,
        \end{aligned}
    \]
    where we bounded the minimum by $4b$ against $a$ and by $4a/\norm{\nabla u(\vb{0})}$ against $2L_ub$.
\end{proof}

\subsection{From local estimates to the whole domain}\label{sec:main}
Compactness lets us restrict the argument to points where the two surfaces meet.

\begin{lemma}[Localisation]\label{lem:localise}
    Let $i\in\qty{1,\dots,N}$, let $j,k\in\qty{0,\dots,N}\smallsetminus\qty{i}$ be distinct, and let $r>0$.
    Then there is $\eps'>0$ such that for all $\eps[1],\eps[2]\in(0,\eps')$,
    \[
        \X\cap\N_{\eps[1]}(f^{ik})\cap\N_{\eps[2]}(f^{ij})\subseteq\N_r\qty(\X\cap f^{ik}\cap f^{ij}).
    \]
\end{lemma}
\begin{proof}
    Suppose that no such $\eps'>0$ exists.
    For each $n\geq1$ choose $\vb{x}_n\in\X$ outside the right-hand side and within distance $1/n$ of both sets on the left.
    By compactness a subsequence converges to some $\vb{x}\in\X$.
    We keep the same notation for this subsequence.
    Both distances tend to zero and the two sets are relatively closed in $\Omega$, so $\vb{x}\in\X\cap f^{ik}\cap f^{ij}$.
    For large $n$ we have $\norm{\vb{x}_n-\vb{x}}<r$, a contradiction.
\end{proof}

\begin{proof}[Proof of Theorem~\ref{thm:dgklnc}]
    We check the four properties of Definition~\ref{def:dgkl} in turn.
    Properties~1, 2 and~4 are routine, and property~\ref{eq:3b} follows from the slab estimate.
    Property~\ref{eq:3a} needs the most work.
    We first show that the overlap of the two neighbourhoods lies close to the points where the two bisectors meet, then apply Lemma~\ref{lem:local} near each such point, and finally add the local bounds.
    Fix $\eps[0]>0$ with $\N_{2\eps[0]}(\X)\subset\Omega$.

    \emph{Properties~1, 2 and~4.}
    Property~1 holds by assumption.
    For each pair of distinct seeds the gradient of the cost difference is continuous and non-zero on the compact set $\X$ by \ref{eq:twist}.
    Taking the smallest of the finitely many positive minima of its norm gives property~2.
    For property~4, $\partial\X$ is a finite union of compact subsets of $\C^2$ hypersurfaces, each covered by finitely many graph charts, so $\H^{d-1}(\partial\X)<\infty$.
    For $j\neq0$, $f^{ij}$ is a $\C^2$ hypersurface, so its intersection with the compact set $\X$ is covered by finitely many graph charts and has finite area.

    \emph{Property~\ref{eq:3b}.}
    Fix $i\in\qty{1,\dots,N}$ and distinct $j,k\in\qty{0,\dots,N}\smallsetminus\qty{i}$.
    As $\eps\to0$, the sets $\X\cap f^{ik}\cap\N_{\eps}(f^{ij})$ decrease to $\X\cap f^{ik}\cap f^{ij}$, since $f^{ij}$ is closed in $\Omega$, and they have finite area by property~4.
    So
    \[
        \lim_{\eps\to0}\H^{d-1}\qty(\X\cap f^{ik}\cap\N_{\eps}(f^{ij})) = \H^{d-1}\qty(\X\cap f^{ik}\cap f^{ij}),
    \]
    and we show that the right-hand side vanishes.
    Suppose first that one of the two indices is $0$, say $k=0$, the case $j=0$ being the same.
    Then the right-hand side is $\H^{d-1}(\partial\X\cap f^{ij})$, which vanishes by Corollary~\ref{cor:slab}, since $f^{ij}$ splits $\X$ by Section~\ref{sec:bisectors}.
    Suppose now that $j,k\neq0$.
    The critical points of $u^{ik}$ on $f^{ij}$ at which $u^{ik}=0$ are the points where $f^{ik}$ and $f^{ij}$ are tangent, that is, the tangencies of $(\vb*{w},\vb{z})$, and those in $\X$ are admissible by hypothesis.
    So Lemma~\ref{lem:slab}, applied to the compact set $F=\X\cap f^{ij}$ with $u=u^{ik}$ and $I=\qty{0}$, gives $\H^{d-1}(\X\cap f^{ik}\cap f^{ij})=0$.

    \emph{Property~\ref{eq:3a}, localisation.}
    Exchanging $j$ and $k$ only exchanges $\eps[1]$ and $\eps[2]$, so we may assume $k\neq0$.
    Then $f^{ik}$ is the zero set of $u^{ik}$.
    Let $L_{u^{ik}}$ be the maximum of $\norm{\nabla u^{ik}}$ over the compact set $\N_{\eps[0]}(\X)$.
    Let $\vb{x}\in\X$ lie within distance $\eps[1]<\eps[0]$ of $f^{ik}$.
    The segment from $\vb{x}$ to a nearest point of $f^{ik}$ has length at most $\eps[1]$, so it lies in $\N_{\eps[0]}(\X)$.
    Along it $u^{ik}$ changes by at most $L_{u^{ik}}\eps[1]$, and $u^{ik}$ vanishes at its end on $f^{ik}$.
    This gives
    \begin{equation}\label{eq:tubeslab}
        \X\cap\N_{\eps[1]}(f^{ik})\subseteq\X\cap\qty{\abs{u^{ik}}\leq L_{u^{ik}}\eps[1]}.
    \end{equation}
    By Lemma~\ref{lem:localise}, for every $r>0$ there is $\eps'\in(0,\eps[0]]$ such that
    \begin{equation}\label{eq:localize}
        \X\cap\N_{\eps[1]}(f^{ik})\cap\N_{\eps[2]}(f^{ij})\subseteq\N_r\qty(\X\cap f^{ik}\cap f^{ij})\qquad\text{for }\eps[1],\eps[2]<\eps'.
    \end{equation}
    In particular, if $\X\cap f^{ik}\cap f^{ij}$ is empty, the left-hand side of \ref{eq:localize} is empty for small $\eps[1],\eps[2]$, and~\ref{eq:3a} holds trivially.

    \emph{Property~\ref{eq:3a}, local estimates.}
    We show that every $\vb{x}_0\in\X\cap f^{ik}\cap f^{ij}$ has an open neighbourhood $U$, and that there are $C,b_0>0$, such that for all $a>0$ and $b\in(0,b_0)$,
    \begin{equation}\label{eq:local3a}
        \L^d\qty(U\cap\qty{\abs{u^{ik}}\leq a}\cap\N_b(f^{ij}))\leq C\,ab.
    \end{equation}
    If $j\neq0$, either $f^{ik}$ crosses the $\C^2$ hypersurface $f^{ij}$ at $\vb{x}_0$, or $\vb{x}_0$ is a tangency of $(\vb*{w},\vb{z})$, which is admissible by hypothesis.
    In both cases the estimate~\ref{eq:local3a} follows from Lemma~\ref{lem:local}, with $\Sigma=f^{ij}$ and $u=u^{ik}$.
    If $j=0$, the pieces of $\partial\X$ that do not contain $\vb{x}_0$ are compact, so we may take $U$ and $b_0$ so small that $\N_{b_0}(U)$ meets none of them.
    A point of $U$ within distance $b<b_0$ of $\partial\X$ then has a nearest point of $\partial\X$ on a piece $P_l$ containing $\vb{x}_0$, so it lies in $\N_b(\Sigma_l)$.
    For each such piece, either $f^{ik}$ crosses $\Sigma_l$ at $\vb{x}_0$, or $\vb{x}_0$ is a contact point of the splitting bisector $f^{ik}$ with $P_l$, which is admissible by \textup{NC}.
    Applying Lemma~\ref{lem:local} with $\Sigma=\Sigma_l$ to each of the finitely many pieces containing $\vb{x}_0$, then intersecting the neighbourhoods and adding the constants, gives \ref{eq:local3a}.

    Cover the compact set $\X\cap f^{ik}\cap f^{ij}$ by finitely many such neighbourhoods $U_1,\dots,U_n$, with constants $C_1,\dots,C_n$ and $b_1,\dots,b_n$.
    Take $r>0$ with $\N_r(\X\cap f^{ik}\cap f^{ij})\subseteq U_1\cup\dots\cup U_n$, and then $\eps'$ as in \ref{eq:localize} for this $r$, also smaller than $b_1,\dots,b_n$.
    For $\eps[1],\eps[2]<\eps'$, the inclusions \ref{eq:tubeslab} and \ref{eq:localize}, and the estimate \ref{eq:local3a} with $a = L_{u^{ik}}\eps[1]$ and $b = \eps[2]$, give
    \[
        \L^d\qty(\X\cap\N_{\eps[1]}(f^{ik})\cap\N_{\eps[2]}(f^{ij}))\leq(C_1+\dots+C_n)\,L_{u^{ik}}\,\eps[1]\eps[2].
    \]
    Taking the smallest $\eps'$ and the largest constant over the finitely many pairs $j,k$, and shrinking $\eps[0]$ to this $\eps'$, gives property~\ref{eq:3a}.
\end{proof}

\section{Costs for which the tangency test is automatic}\label{sec:cost}
When can we check NC and leave the tangencies between bisectors to the cost?
We give two answers in Corollary~\ref{cor:admissible}.
Under Loeper's condition, Proposition~\ref{prop:squeeze} rules out tangencies by showing that one cell would have zero volume.
We apply this to the box in Example~\ref{ex:box}.

Under the reversed strict Ma--Trudinger--Wang condition, tangencies are possible.
Lemma~\ref{lem:hessian} and Corollary~\ref{cor:definite} show that they are definite, which suffices in dimension at least three.
Example~\ref{ex:ball} gives a cost and a domain where this argument applies.

\subsection{Charts and Loeper's condition}\label{sec:chart}
The following map gives coordinates adapted to one seed.

\begin{defn}[{$c$-exponential map \cite[Remark~4.4]{Kitagawa:2019}}]\label{def:cexp}
    Assume that $c\in \C^1(\Omega\times\Y)$ satisfies the dual twist, that is, for each $\vb{y}\in\Y$ the map $\vb{x}\mapsto-\nabla_{\vb{y}}c(\vb{x},\vb{y})$ is injective on $\Omega$.
    The \emph{$c$-exponential map} at $\vb{y}$ is its inverse,
    \[
        \exp^c_{\vb{y}}(\vb{p}):=\qty(-\nabla_{\vb{y}}c(\cdot,\vb{y}))^{-1}(\vb{p}),
    \]
    defined for $\vb{p}$ in $\X_{\vb{y}}:=-\nabla_{\vb{y}}c(\Omega,\vb{y})$.
    We write $\hat{\X}_{\vb{y}}:=(\exp^c_{\vb{y}})^{-1}(\X)$, and for the seeds $\Phi_i:=\exp^c_{\vb{z}^i}$ and $\hat{\X}_i:=\Phi_i^{-1}(\X)$.
\end{defn}

Points of $\X$ are denoted $\vb{x}$ and points of a chart $\vb{p}$.
For the quadratic cost, $-\nabla_{\vb{y}}c(\vb{x},\vb{y})=\vb{x}-\vb{y}$, so $\exp^c_{\vb{y}}(\vb{p})=\vb{y}+\vb{p}$ is a translation.

We use the canonical charts defined above.
The formulation of \cite[Definition~1.1]{Kitagawa:2019} allows other charts for the given seeds.
The geometric arguments below use only the stated properties of these charts.

\begin{defn}[Quasi-convexity]
    A function $u$ on a convex set $U\subseteq\R^d$ is \emph{quasi-convex} if for every $t\in\R$ the sublevel set $\qty{\vb{p}\in U: u(\vb{p})\leq t}$ is convex.
\end{defn}
Convex and affine functions are quasi-convex.
So is $-e^{-\norm{\vb{p}}^2}$, which is not convex.

\begin{defn}[{$c$-convexity \cite[Definition~1.2]{Kitagawa:2019}}]\label{def:cconvex}
    A set $\X\subset\Omega$ is \emph{$c$-convex} if $\hat{\X}_{\vb{y}}$ is convex for every $\vb{y}\in\Y$.
\end{defn}

\begin{defn}[{Loeper's condition \cite[Definition~1.1]{Kitagawa:2019}}]\label{def:loeper}
    The cost $c$ satisfies \emph{Loeper's condition} if for every $\vb{y}\in\Y$ the chart domain $\X_{\vb{y}}$ is convex, $\exp^c_{\vb{y}}:\X_{\vb{y}}\to\Omega$ is a $\C^{1,1}$ diffeomorphism, and for every $\vb{z}\neq\vb{y}$ in $\Y$ the function
    \[
        u_{\vb{y}\vb{z}}\circ\exp^c_{\vb{y}}:\vb{p}\longmapsto c\qty(\exp^c_{\vb{y}}(\vb{p}),\vb{y})-c\qty(\exp^c_{\vb{y}}(\vb{p}),\vb{z})
    \]
    is quasi-convex on $\X_{\vb{y}}$.
\end{defn}
For the quadratic cost on $\R^d$ this function is affine, so Loeper's condition holds, and $c$-convexity is ordinary convexity.
Section~\ref{sec:mtw} explains how Loeper's condition is related to the condition of Ma, Trudinger and Wang.

\subsection{Cells in charts}\label{sec:cells}
In the chart of a seed, the objects of Section~\ref{sec:bisectors} keep their names and gain a hat.
In the chart of $\vb{z}^i$ we write, for $j\in\qty{1,\dots,N}\smallsetminus\qty{i}$,
\[
    \hat u^{ij}:= u^{ij}\circ\Phi_i,\qquad \hat S^{ij}:=\Phi_i^{-1}(S^{ij}),\qquad \hat f^{ij}:=\Phi_i^{-1}(f^{ij}),\qquad \hat L^i_c:=\Phi_i^{-1}(L^i_c),
\]
so that $\hat S^{ij}=\qty{\hat u^{ij}\leq0}$ and $\hat f^{ij}=\qty{\hat u^{ij}=0}$ in $\X_{\vb{z}^i}$.
For objects with two indices, the hat always refers to the chart of the seed named by the first index.
Since $f^{i0}=\partial\X$ and $S^{i0}=\X$, we also have $\hat f^{i0}=\partial\hat{\X}_i$ and $\hat S^{i0}=\hat{\X}_i$.
For the quadratic cost on $\R^d$ the chart is a translation, so $\hat u^{ij}$ is affine and $\hat S^{ij}$ is a half-space.

We recall the facts about convex sets needed for this part of the proof.

For a convex set $C\subseteq\R^d$ and $\vb{p}\in C$, the \emph{normal cone} of $C$ at $\vb{p}$ is
\[
    N_C(\vb{p}):=\qty{\vb{v}\in\R^d:\langle\vb{v},\vb{p}'-\vb{p}\rangle\leq0\text{ for all } \vb{p}'\in C},
\]
as in \cite[Definition~3.1]{Kitagawa:2019}, and its elements are called normals to $C$ at $\vb{p}$.
We write $\vu{n}$ for unit normals.
Every point of $C\cap\partial C$ has a non-zero normal.
If $C'\subseteq C$ is convex and $\vb{p}\in C'$, then $N_C(\vb{p})\subseteq N_{C'}(\vb{p})$.

The normal cone depends only on $C$ near $\vb{p}$, so two convex sets that agree on a neighbourhood of $\vb{p}$ have the same normal cone there.
Limits of normals are normals.
Indeed, if $\vb{v}_n\in N_C(\vb{p}_n)$ with $\vb{p}_n\to\vb{p}\in C$ and $\vb{v}_n\to\vb{v}$, then letting $n\to\infty$ in $\langle\vb{v}_n,\vb{p}'-\vb{p}_n\rangle\leq0$ gives $\langle\vb{v},\vb{p}'-\vb{p}\rangle\leq0$ for every $\vb{p}'\in C$.

\begin{lemma}[Convexity of sublevel sets]\label{lem:cells}
    Assume \ref{eq:twist} and Loeper's condition, and let $i\neq j$ be seeds.
    \begin{enumerate}
        \item For every $t\in\R$, the set $\qty{\hat u^{ij}\leq t}$ is convex, its boundary in $\X_{\vb{z}^i}$ is $\qty{\hat u^{ij}=t}$, and at each point $\vb{p}$ of that boundary its normal cone is the ray spanned by $\nabla\hat u^{ij}(\vb{p})$.
        \item If $\X$ is $c$-convex, then $\hat L^i_c$ is convex.
    \end{enumerate}
\end{lemma}
\begin{proof}
    We have $\hat u^{ij}=u_{\vb{z}^i\vb{z}^j}\circ\Phi_i-(w^i-w^j)$, which is the function of Definition~\ref{def:loeper} with $\vb{y}=\vb{z}^i$ and $\vb{z}=\vb{z}^j$, shifted by a constant.
    So it is quasi-convex, and $\qty{\hat u^{ij}\leq t}$ is one of its sublevel sets.
    By the chain rule, $\nabla\hat u^{ij}(\vb{p})=D\Phi_i(\vb{p})^T\nabla u^{ij}(\vb{x})$ with $\vb{x}=\Phi_i(\vb{p})$.
    The matrix is invertible, and $\nabla u^{ij}(\vb{x})=\nabla_{\vb{x}}c(\vb{x},\vb{z}^i)-\nabla_{\vb{x}}c(\vb{x},\vb{z}^j)$ is non-zero by \ref{eq:twist}.
    Near a point where $\hat u^{ij}=t$ there are therefore points where $\hat u^{ij}>t$ and points where $\hat u^{ij}<t$, so the level set $\qty{\hat u^{ij}=t}$ is the boundary of $\qty{\hat u^{ij}\leq t}$ in $\X_{\vb{z}^i}$.

    Let $\vb{p}$ lie on this level set and let $\vu{n}$ be a unit normal to $\qty{\hat u^{ij}\leq t}$ at $\vb{p}$.
    For any $\vb{v}$ with $\langle\nabla\hat u^{ij}(\vb{p}),\vb{v}\rangle<0$, the points $\vb{p}+s\vb{v}$ lie in $\qty{\hat u^{ij}\leq t}$ for small $s>0$, so $\langle\vu{n},\vb{v}\rangle\leq0$.
    A vector that is non-positive on this open half-space is a non-negative multiple of $\nabla\hat u^{ij}(\vb{p})$, so $\vu{n}$ is the unit vector along $\nabla\hat u^{ij}(\vb{p})$.
    Since a boundary point of a convex set has a non-zero normal, the normal cone at $\vb{p}$ is the ray spanned by $\nabla\hat u^{ij}(\vb{p})$.

    Now applying the bijection $\Phi_i^{-1}$ to $L^i_c=\X\cap\bigcap_{j\neq i}S^{ij}$ gives $\hat L^i_c=\hat{\X}_i\cap\bigcap_{j\neq i}\hat S^{ij}$.
    The set $\hat{\X}_i$ is convex because $\X$ is $c$-convex, each $\hat S^{ij}$ is convex by part~1 with $t=0$, and an intersection of convex sets is convex.
\end{proof}

\subsection{Why two bisectors cannot be tangent}\label{sec:squeeze}
In the chart of a seed the sets $\hat S^{ij}$ are convex by Lemma~\ref{lem:cells}, so a cell of positive volume cannot lie in two of them that are supported from opposite sides by one hyperplane.
This squeezing argument gives both parts of the next proposition.

\begin{prop}[Transversality]\label{prop:squeeze}
    Assume \ref{eq:twist} and Loeper's condition, and let $(\vb*{w},\vb{z})$ satisfy the volume bound~\ref{eq:volume}.
    \begin{enumerate}
        \item For distinct $i,j,k\in\qty{1,\dots,N}$, the gradients $\nabla u^{ij}$ and $\nabla u^{ik}$ are not parallel at any point of $\X\cap f^{ij}\cap f^{ik}$.
        \item If moreover $\X$ is $c$-convex, then for $i\neq j$ in $\qty{1,\dots,N}$ and $\vb{p}\in\partial\hat\X_i\cap\hat f^{ij}$, neither $\nabla\hat u^{ij}(\vb{p})$ nor $-\nabla\hat u^{ij}(\vb{p})$ is a normal to $\hat\X_i$ at $\vb{p}$.
    \end{enumerate}
\end{prop}
\begin{proof}
    Suppose for a contradiction that $\vb{x}\in\X\cap f^{ij}\cap f^{ik}$ and that $\nabla u^{ij}(\vb{x})$ and $\nabla u^{ik}(\vb{x})$ are parallel.
    Because $u^{ij}+u^{jk}+u^{ki}=0$ on $\Omega$, we also have $u^{jk}(\vb{x})=0$ and
    \[
        \nabla u^{ij}(\vb{x}) + \nabla u^{jk}(\vb{x}) + \nabla u^{ki}(\vb{x}) = \vb{0}.
    \]
    By \ref{eq:twist} all three gradients are non-zero, and since $\nabla u^{ij}(\vb{x})$ and $\nabla u^{ki}(\vb{x})=-\nabla u^{ik}(\vb{x})$ are parallel, all three lie on one line through $\vb{0}$.
    Two of them must therefore point in the same direction.
    Relabelling the three seeds if necessary, we may assume that $\nabla u^{ij}(\vb{x})$ and $\nabla u^{jk}(\vb{x})$ point in the same direction, so $\nabla u^{ji}(\vb{x})=-\nabla u^{ij}(\vb{x})$ and $\nabla u^{jk}(\vb{x})$ point in opposite directions.

    Work in the chart $\Phi_j$ of $\vb{z}^j$ and set $\vb{p}:=\Phi_j^{-1}(\vb{x})$.
    By the chain rule,
    \[
        \nabla\hat u^{ji}(\vb{p}) = D\Phi_j(\vb{p})^T\nabla u^{ji}(\vb{x}),
        \qquad
        \nabla\hat u^{jk}(\vb{p}) = D\Phi_j(\vb{p})^T\nabla u^{jk}(\vb{x}).
    \]
    Since $D\Phi_j(\vb{p})^T$ is invertible, these two gradients are non-zero and point in opposite directions.
    With $\vu{n}:=\nabla\hat u^{jk}(\vb{p})/\norm{\nabla\hat u^{jk}(\vb{p})}$, we have $\nabla\hat u^{ji}(\vb{p})/\norm{\nabla\hat u^{ji}(\vb{p})}=-\vu{n}$.
    By Lemma~\ref{lem:cells}, part~1, both $\hat S^{jk}$ and $\hat S^{ji}$ are convex sets with $\vb{p}$ on their boundaries, so $\vu{n}\in N_{\hat S^{jk}}(\vb{p})$ and $-\vu{n}\in N_{\hat S^{ji}}(\vb{p})$.
    Every $\vb{p}'\in\hat S^{jk}\cap\hat S^{ji}$ therefore satisfies both $\langle\vu{n},\vb{p}'-\vb{p}\rangle\leq 0$ and $\langle-\vu{n},\vb{p}'-\vb{p}\rangle\leq 0$, so $\hat S^{jk}\cap\hat S^{ji}$ lies in the hyperplane $\qty{\vb{p}'\in\R^d : \langle\vu{n},\vb{p}'-\vb{p}\rangle=0}$.
    Since $\hat L^j_c\subseteq\hat S^{jk}\cap\hat S^{ji}$, we get $\L^d(\hat L^j_c)=0$.
    The map $\Phi_j$ is $\C^{1,1}$ on $\X_{\vb{z}^j}$ and hence Lipschitz on the compact set $\hat{\X}_j$, so $\L^d(L^j_c)=\L^d(\Phi_j(\hat L^j_c))=0$, contradicting the volume bound~\ref{eq:volume}.

    The gradient $\nabla\hat u^{ij}(\vb{p})=D\Phi_i(\vb{p})^T\nabla u^{ij}(\Phi_i(\vb{p}))$ is non-zero by \ref{eq:twist}, since $D\Phi_i(\vb{p})$ is invertible.
    Suppose for a contradiction that $-\nabla\hat u^{ij}(\vb{p})$ is a normal to $\hat\X_i$ at $\vb{p}$, so that every $\vb{p}'\in\hat\X_i$ satisfies $\langle\nabla\hat u^{ij}(\vb{p}),\vb{p}'-\vb{p}\rangle\geq0$.
    By part~1 of Lemma~\ref{lem:cells} with $t=0$, the gradient $\nabla\hat u^{ij}(\vb{p})$ is a normal to $\hat S^{ij}$ at $\vb{p}$, so every $\vb{p}'\in\hat S^{ij}$ satisfies $\langle\nabla\hat u^{ij}(\vb{p}),\vb{p}'-\vb{p}\rangle\leq0$.
    Hence $\hat L^i_c\subseteq\hat\X_i\cap\hat S^{ij}$ lies in a hyperplane, and $\L^d(L^i_c)=0$ as above, contradicting the volume bound~\ref{eq:volume}.

    Suppose now that $\nabla\hat u^{ij}(\vb{p})$ is a normal to $\hat\X_i$ at $\vb{p}$, and let $\vb{q}:=\Phi_j^{-1}(\Phi_i(\vb{p}))$, which lies in $\partial\hat\X_j\cap\hat f^{ji}$.
    The transition map $\Phi_i^{-1}\circ\Phi_j$ sends $\vb{q}$ to $\vb{p}$, and $\hat u^{ji}=-\hat u^{ij}\circ\Phi_i^{-1}\circ\Phi_j$ because $u^{ji}=-u^{ij}$, so the chain rule gives
    \[
        \nabla\hat u^{ji}(\vb{q})=-D\qty(\Phi_i^{-1}\circ\Phi_j)(\vb{q})^T\,\nabla\hat u^{ij}(\vb{p}).
    \]
    Let $\vb{q}'\in\hat\X_j$.
    For $s\in(0,1]$ the point $\vb{q}+s(\vb{q}'-\vb{q})$ lies in the convex set $\hat\X_j$, so its image under the transition map lies in $\hat\X_i$, and since $\nabla\hat u^{ij}(\vb{p})$ is a normal to $\hat\X_i$ at $\vb{p}$,
    \[
        \big\langle\nabla\hat u^{ij}(\vb{p}),\,\Phi_i^{-1}\circ\Phi_j\qty(\vb{q}+s(\vb{q}'-\vb{q}))-\vb{p}\big\rangle\leq0.
    \]
    Dividing by $s$ and letting $s\to0$ gives $\langle-\nabla\hat u^{ji}(\vb{q}),\vb{q}'-\vb{q}\rangle\leq0$.
    So $-\nabla\hat u^{ji}(\vb{q})$ is a normal to $\hat\X_j$ at $\vb{q}$, which the first case excludes with $i$ and $j$ exchanged.
\end{proof}

For the quadratic cost, the gradients $\nabla u^{ij}=\vb{z}^j-\vb{z}^i$ and $\nabla u^{ik}=\vb{z}^k-\vb{z}^i$ are parallel exactly when the three seeds are collinear, and the proof of part~1 is then the argument of \cite[Proposition~2]{deGournay:2019} for the middle seed.

\subsection{The classical hypotheses exclude contacts}

\begin{cor}[Exclusion of contacts]\label{cor:exclude}
    Assume \ref{eq:twist} and Loeper's condition.
    \begin{enumerate}
        \item If $(\vb*{w},\vb{z})$ satisfies the volume bound~\ref{eq:volume}, it has no tangency in $\X$.
        \item If $\X$ is $c$-convex with piecewise $\C^2$ boundary, no splitting bisector has a contact point with $\partial\X$, so $(c,\X)$ satisfies \textup{NC}.
    \end{enumerate}
\end{cor}
\begin{proof}
    Part~1 follows from the first assertion of Proposition~\ref{prop:squeeze}, since a tangency is a point of $f^{ij}\cap f^{ik}$ at which $\nabla u^{ij}$ and $\nabla u^{ik}$ are parallel.

    For part~2, suppose for a contradiction that $\vb{x}_0$ is a contact point of a splitting bisector $f_{\vb{y}\vb{z}}(t)$ with a piece $P$ of $\partial\X$, contained in the hypersurface $\Sigma$.
    Consider the configuration with the two seeds $\vb{z}^1=\vb{y}$ and $\vb{z}^2=\vb{z}$, and weights with $w^1-w^2=t$.
    Then $u^{12}=u_{\vb{y}\vb{z}}-t$ and $f^{12}=f_{\vb{y}\vb{z}}(t)$, and the two cells are $\X\cap\qty{u_{\vb{y}\vb{z}}\leq t}$ and $\X\cap\qty{u_{\vb{y}\vb{z}}\geq t}$.
    Since the bisector splits $\X$, and $\X$ is the closure of its interior, both cells contain interior points of $\X$ at which the inequality is strict, so both have positive volume.
    Thus the volume bound~\ref{eq:volume} holds for this configuration with some $m_0>0$, and part~2 of Proposition~\ref{prop:squeeze} applies to it at $\vb{x}_0\in\partial\X\cap f^{12}$.

    Work in the chart of $\vb{z}^1$, and let $\vb{p}_0:=\Phi_1^{-1}(\vb{x}_0)$, which lies in $\partial\hat{\X}_1\cap\hat f^{12}$.
    Let $\vu{n}$ be a unit normal to the hypersurface $\Phi_1^{-1}(\Sigma)$ at $\vb{p}_0$.
    We claim that $\vu{n}$ or $-\vu{n}$ is a normal to the convex set $\hat{\X}_1$ at $\vb{p}_0$.
    The image $\Phi_1^{-1}(P)$ is the closure, in $\Phi_1^{-1}(\Sigma)$, of an open subset of $\Phi_1^{-1}(\Sigma)$.
    First let $\vb{p}$ be a point of this open subset, and let $\vb{v}$ be a non-zero normal to $\hat{\X}_1$ at $\vb{p}$.
    Every $\C^1$ curve through $\vb{p}$ in this open subset stays in $\hat{\X}_1$.
    So the displacement from $\vb{p}$ along the curve has non-positive inner product with $\vb{v}$, whichever way the curve is traversed, and the tangent vector of the curve at $\vb{p}$ is orthogonal to $\vb{v}$.
    Hence $\vb{v}$ is orthogonal to the tangent plane of $\Phi_1^{-1}(\Sigma)$ at $\vb{p}$, and one of the two unit normals of $\Phi_1^{-1}(\Sigma)$ at $\vb{p}$ is a normal to $\hat{\X}_1$.
    The point $\vb{p}_0$ is a limit of such points $\vb{p}_n$.
    The unit normals of $\Phi_1^{-1}(\Sigma)$ vary continuously, so after passing to a subsequence the normals to $\hat{\X}_1$ chosen at $\vb{p}_n$ converge to $\vu{n}$ or $-\vu{n}$.
    Limits of normals are normals, by Section~\ref{sec:cells}, and this proves the claim.

    Since $\vb{x}_0$ is a contact point, $f^{12}$ and $\Sigma$ are tangent at $\vb{x}_0$.
    The chart is a diffeomorphism, so $\hat f^{12}$ and $\Phi_1^{-1}(\Sigma)$ are tangent at $\vb{p}_0$, and $\nabla\hat u^{12}(\vb{p}_0)$ is a non-zero multiple of $\vu{n}$.
    By the claim, $\nabla\hat u^{12}(\vb{p}_0)$ or $-\nabla\hat u^{12}(\vb{p}_0)$ is a normal to $\hat\X_1$ at $\vb{p}_0$, contradicting Proposition~\ref{prop:squeeze}, part~2.
    So no splitting bisector has a contact point with $\partial\X$, and \textup{NC} holds because it only constrains such contact points.
\end{proof}

\subsection{The compressible semi-geostrophic box}

In the compressible semi-geostrophic equations the source density is the product of fluid density and potential temperature \cite{Bourne:2025}.
As the atmosphere compresses or expands, the source measure can change.
At each time it is determined by minimising the geostrophic energy for the current target measure.
The advantage of NC here is that we can check it once for the cost and the box, independently of the evolving source measure.

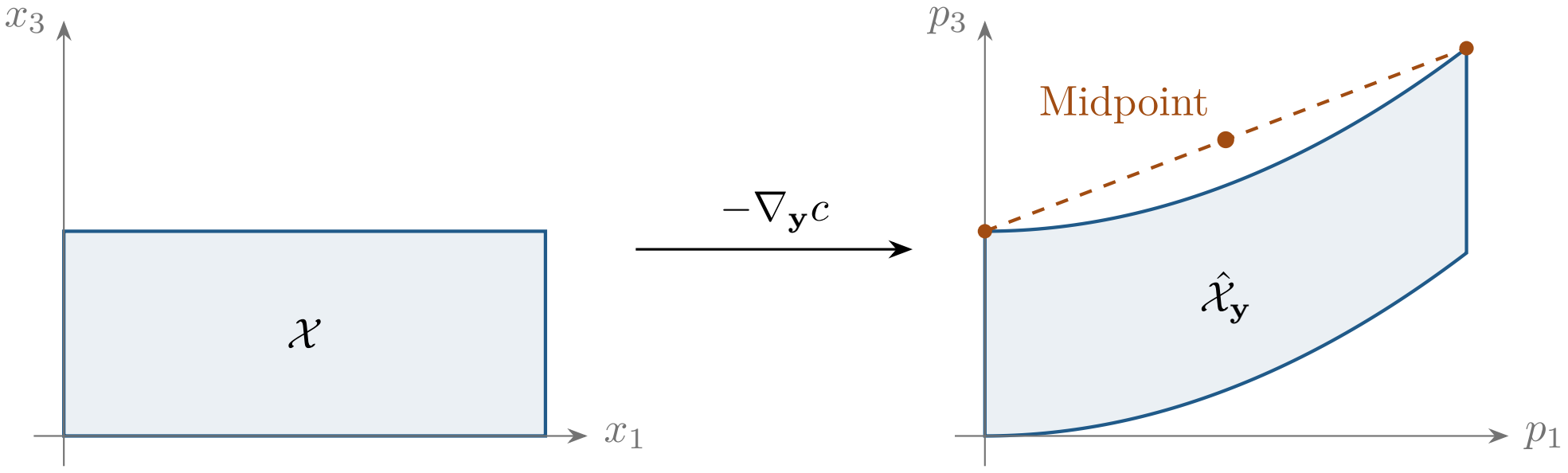
\begin{figure}[htbp]
\centering
\begin{tikzpicture}[font=\small,>=Stealth]
    \filldraw[fill=cellblue!9,draw=cellblue,thick] (0,0) rectangle (4,1.7);
    \node at (2,.85) {$\X$};
    \draw[->,black!55] (-.25,0)--(4.35,0) node[right] {$x_1$};
    \draw[->,black!55] (0,-.25)--(0,3.45) node[left] {$x_3$};
    \draw[->,semithick] (4.75,1.55)--(7.05,1.55) node[midway,above] {$-\nabla_{\vb{y}}c$};
    \begin{scope}[xshift=7.65cm]
        \filldraw[draw=cellblue,fill=cellblue!9,thick]
            plot[domain=0:4,samples=65] (\x,{.095*\x*\x})
            -- plot[domain=4:0,samples=65] (\x,{1.7+.095*\x*\x}) --cycle;
        \draw[->,black!55] (-.25,0)--(4.35,0) node[right] {$p_1$};
        \draw[->,black!55] (0,-.25)--(0,3.45) node[left] {$p_3$};
        \node at (2,1.15) {$\hat{\X}_{\vb{y}}$};
        \draw[cellgold,thick,dashed] (0,1.7)--(4,3.22);
        \fill[cellgold] (0,1.7) circle(1.7pt) (4,3.22) circle(1.7pt) (2,2.46) circle(2pt);
        \node[cellgold,above left] at (2,2.46) {Midpoint};
    \end{scope}
\end{tikzpicture}
\caption{A vertical section of the box and its image in the chart of $\vb{y}=\qty(0,0,1)$, with the vertical origins shifted and the axes rescaled.
The midpoint of the two marked points on the upper boundary lies outside the image.}
\label{fig:boxchart}
\end{figure}

\begin{example}[The box]\label{ex:box}
    Let $d=3$, $\Omega=\R^3$, $\Y=\R^2\times(0,\infty)$ and $\X=[0,\ell_1]\times[0,\ell_2]\times[h_0,h_1]$.
    We write $\vb{x}=(\vb{x}',x_3)$, where $\vb{x}'\in\R^2$ collects the two horizontal coordinates, and similarly for points of $\Y$.
    The compressible semi-geostrophic cost of \cite{Lavier:2025} is
    \[
        c(\vb{x},\vb{y})=\frac{1}{y_3}\qty(\frac{\f^2}{2}\norm{\vb{x}'-\vb{y}'}^2+g\,x_3),
    \]
    where $\f\ne 0$ is the Coriolis parameter and $g>0$ is the acceleration due to gravity.
    In the chart of $\vb{y}$,
    \[
        \exp^c_{\vb{y}}(\vb{p})=\qty(\vb{y}'+\frac{y_3}{\f^2}\,\vb{p}',\ \frac{y_3^2}{g}\qty(p_3-\frac{\norm{\vb{p}'}^2}{2\f^2})).
    \]
    Then $c$ satisfies \ref{eq:twist} and Loeper's condition, $(c,\X)$ satisfies \textup{NC}, and $\X$ is not $c$-convex.

    Since $\nabla_{\vb{x}}c(\vb{x},\vb{y}) = \qty(\f^2(\vb{x}'-\vb{y}'),\,g)/y_3$ determines $\vb{y}$, \ref{eq:twist} holds.
    Substituting the chart map into the cost gives $c(\vb{x},\vb{y})=y_3\,p_3$ and
    \[
        z_3\,c(\vb{x},\vb{z}) = \frac{\f^2}{2}\norm{\vb{y}'-\vb{z}'}^2 + y_3\langle\vb{y}'-\vb{z}',\vb{p}'\rangle + y_3^2\,p_3.
    \]
    So $u_{\vb{y}\vb{z}}\circ\exp^c_{\vb{y}}$ is affine, the chart domain $\X_{\vb{y}}$ is $\R^3$, and $\exp^c_{\vb{y}}$ is a diffeomorphism of $\R^3$ whose components are polynomials of degree at most two, hence $\C^{1,1}$.
    So Loeper's condition holds.

    In the original coordinates, a short computation gives
    \[
        u_{\vb{y}\vb{z}}(\vb{x}) = \frac{\f^2}{2}\qty(\frac{1}{y_3}-\frac{1}{z_3})\norm{\vb{x}'}^2 + \langle\vb{b},\vb{x}'\rangle + g\qty(\frac{1}{y_3}-\frac{1}{z_3})x_3 + \text{const},
    \]
    where $\vb{b} := \f^2\qty(\vb{z}'/z_3-\vb{y}'/y_3)$.
    The pieces of $\partial\X$ are the six sides of the box.
    If $y_3\neq z_3$, the derivative of $u_{\vb{y}\vb{z}}$ in the vertical direction is non-zero, and this direction is tangent to the four vertical sides, so there are no contact points with them.
    On the two horizontal sides the restricted Hessian is $\f^2(1/y_3-1/z_3)$ times the identity, so every contact point there is definite, hence admissible.
    If $y_3 = z_3$, then $u_{\vb{y}\vb{z}}$ is affine with non-zero horizontal gradient $\vb{b}$.
    There are no contact points with the horizontal sides, and a vertical side has contact points only if the bisector is the plane containing that side.
    Then $\X$ lies on one side of the bisector, which does not split $\X$.
    So $(c,\X)$ satisfies \textup{NC}.

    Figure~\ref{fig:boxchart} shows why the box fails to be $c$-convex.
    In the chart of $\vb{y} = (0,0,1)$ it becomes
    \[
        \qty{\vb{p}: \vb{p}'\in\f^2[0,\ell_1]\times\f^2[0,\ell_2],\ gh_0\leq p_3-\tfrac{1}{2\f^2}\norm{\vb{p}'}^2\leq gh_1},
    \]
    the region between two paraboloids.
    Its upper boundary is the graph of the strictly convex function $gh_1+\tfrac{1}{2\f^2}\norm{\vb{p}'}^2$, so the midpoint of two of its points with different $\vb{p}'$ lies outside the region.
\end{example}

The cells in the chart are intersections of half-spaces with the nonconvex region between the paraboloids.
Corollary~\ref{cor:admissible}, part~a, recovers the direct verification of the dGKL estimates for this box in \cite{Lavier:2025}.
A related geometry occurs in \cite{Egan:2025}.

\subsection{Tangencies and the Ma--Trudinger--Wang condition}\label{sec:mtw}
We turn to the second case of Corollary~\ref{cor:admissible}.
At a tangency the three seeds lie on a single $c$-segment.
We will read the sign of the restricted Hessian from the variation of the cost along this segment.
For this we use the differential condition introduced by Ma, Trudinger and Wang \cite{Ma:2005} with the inequality reversed.

\begin{defn}[MTW costs]\label{def:mtw}
    We call $c$ an \emph{MTW cost} if $c\in\C^4(\Omega\times\Y)$ satisfies \ref{eq:twist}, its mixed Hessian $\nabla^2_{\vb{x}\vb{y}}c$ is non-singular, and the set $\Y_{\vb{x}}:=-\nabla_{\vb{x}}c(\vb{x},\Y)$ is convex for every $\vb{x}\in\X$.
\end{defn}

For an MTW cost and every $\vb{x}\in\X$, the map $\vb{y}\mapsto-\nabla_{\vb{x}}c(\vb{x},\vb{y})$ is a diffeomorphism from $\Y$ onto $\Y_{\vb{x}}$, by \ref{eq:twist} and the inverse function theorem, and we write $\exp^c_{\vb{x}}:\Y_{\vb{x}}\to\Y$ for its inverse.
A \emph{$c$-segment} with base $\vb{x}\in\X$ is a curve $s\mapsto\vb{z}(s):=\exp^c_{\vb{x}}(\vb{q}_0+s\vb{v})$ in $\Y$, where $\vb{q}_0\in\Y_{\vb{x}}$ and $\vb{v}\in\R^d\smallsetminus\qty{\vb{0}}$.
For the quadratic cost it is a straight segment.
For $\vb*{\xi}\in\R^d$ we write $c_{\vb*{\xi}\vb*{\xi}}(\vb{x},\vb{z}):=\langle\nabla^2_{\vb{x}\vb{x}}c(\vb{x},\vb{z})\vb*{\xi},\vb*{\xi}\rangle$.

\begin{defn}[{Ma--Trudinger--Wang conditions \cite{Ma:2005,Loeper:2009}}]\label{def:a3}
    An MTW cost $c$ satisfies the \emph{weak Ma--Trudinger--Wang condition} \textup{A3w} if for every $\vb{x}\in\X$, every $c$-segment $\vb{z}(s)$ with base $\vb{x}$ and direction $\vb{v}$, and every $\vb*{\xi}\perp\vb{v}$,
    \[
        \dv[2]{s}c_{\vb*{\xi}\vb*{\xi}}(\vb{x},\vb{z}(s))\leq0.
    \]
    It satisfies the \emph{strict condition} \textup{A3} if the inequality is strict whenever $\vb*{\xi}\neq\vb{0}$, and the \emph{reversed condition} \textup{A3} if
    \begin{equation}\label{eq:revA3}
        \dv[2]{s}c_{\vb*{\xi}\vb*{\xi}}(\vb{x},\vb{z}(s))>0\qquad\text{whenever }\vb*{\xi}\neq\vb{0}.
    \end{equation}
\end{defn}

In words, \textup{A3w} says that $s\mapsto-c_{\vb*{\xi}\vb*{\xi}}(\vb{x},\vb{z}(s))$ is convex along every $c$-segment, for directions $\vb*{\xi}$ orthogonal to it.
The quadratic cost satisfies \textup{A3w} with equality, since $c_{\vb*{\xi}\vb*{\xi}}=\norm{\vb*{\xi}}^2$.

For smooth costs under the appropriate convexity hypotheses, \textup{A3} gives interior regularity of optimal maps between smooth positive densities \cite{Ma:2005}.
Under the hypotheses of \cite[Theorems~3.1 and~3.2]{Loeper:2009}, failure of \textup{A3w} allows a discontinuous optimal map, and \textup{A3w} is equivalent to the corresponding geometric condition.
See also \cite[Remark~4.4]{Kitagawa:2019} for its relation to the charts used here.

Changing the sign of the cost preserves the $c$-segments up to a change of direction and reverses the sign of the second derivative in \ref{eq:revA3}.
For instance, the cost $-\sqrt{1+\norm{\vb{x}-\vb{y}}^2}$ satisfies the reversed inequality \cite[Section~3.4]{Loeper:2009}.
The second example in \cite[Section~3.4]{Loeper:2009} similarly gives the reversed inequality for $1-\sqrt{1-\norm{\vb{x}-\vb{y}}^2}$ on $\norm{\vb{x}-\vb{y}}<1$.
This cost agrees with the quadratic cost up to terms of order $\norm{\vb{x}-\vb{y}}^4$.

The cost $\log\norm{\vb{x}-\vb{y}}$ satisfies the reversed inequality away from the diagonal.
Loeper \cite[Section~3.4, p.~261]{Loeper:2009} notes that its negative satisfies the strict inequality in Euclidean space.

\subsection{The sign of the restricted Hessian}
At a tangency the three seeds lie on a single $c$-segment.
The next identity expresses the restricted Hessian in terms of a second derivative along that segment.

\begin{lemma}[Restricted Hessian along a $c$-segment]\label{lem:hessian}
    Let $c$ be an MTW cost and let $\vb{x}_0\in\X$ be a tangency of $(\vb*{w},\vb{z})$, with
    \[
        \nabla u^{ik}(\vb{x}_0)=\lambda\nabla u^{ij}(\vb{x}_0).
    \]
    Then $\lambda$ is neither $0$ nor $1$.
    With $\vb{v}:=\nabla u^{ij}(\vb{x}_0)$, the seeds $\vb{z}^i$, $\vb{z}^j$ and $\vb{z}^k$ lie at $s=0$, $s=1$ and $s=\lambda$ on the $c$-segment
    \[
        \vb{z}(s):=\exp^c_{\vb{x}_0}\qty(-\nabla_{\vb{x}}c(\vb{x}_0,\vb{z}^i)+s\vb{v}).
    \]
    For every $\vb*{\xi}\perp\vb{v}$ there is $\bar s$ between the smallest and the largest of $0$, $1$ and $\lambda$ such that
    \[
        \left\langle\nabla^2_{f^{ij}}u^{ik}(\vb{x}_0)\vb*{\xi},\vb*{\xi}\right\rangle=-\frac{\lambda(\lambda-1)}{2}\eval{\dv[2]{s}c_{\vb*{\xi}\vb*{\xi}}(\vb{x}_0,\vb{z}(s))}_{s=\bar s}.
    \]
\end{lemma}
\begin{proof}
    By \ref{eq:twist}, $\nabla u^{ik}(\vb{x}_0)\neq\vb{0}$, so $\lambda\neq 0$.
    If $\lambda=1$, then $\nabla u^{ik}(\vb{x}_0)=\nabla u^{ij}(\vb{x}_0)$ and hence $\nabla_{\vb{x}}c(\vb{x}_0,\vb{z}^j)=\nabla_{\vb{x}}c(\vb{x}_0,\vb{z}^k)$, contradicting \ref{eq:twist} because $\vb{z}^j\neq\vb{z}^k$.
    Thus $0$, $1$ and $\lambda$ are distinct.

    Write $\vb{q}^l:=-\nabla_{\vb{x}}c(\vb{x}_0,\vb{z}^l)\in\Y_{\vb{x}_0}$ for $l\in\qty{i,j,k}$.
    Then $\vb{v}=\vb{q}^j-\vb{q}^i$, and the relation $\nabla u^{ik}(\vb{x}_0)=\lambda\nabla u^{ij}(\vb{x}_0)$ reads $\vb{q}^k-\vb{q}^i=\lambda\vb{v}$.
    Because $\Y_{\vb{x}_0}$ is convex, $\vb{q}^i+s\vb{v}$ stays in $\Y_{\vb{x}_0}$ for every $s$ in the closed interval between the smallest and the largest of $0$, $1$ and $\lambda$.
    The $c$-segment $\vb{z}(s)=\exp^c_{\vb{x}_0}(\vb{q}^i+s\vb{v})$ is therefore defined on this interval and satisfies $\vb{z}(0)=\vb{z}^i$, $\vb{z}(1)=\vb{z}^j$ and $\vb{z}(\lambda)=\vb{z}^k$.

    Fix $\vb*{\xi}\perp\vb{v}$ and set $h(s):= c_{\vb*{\xi}\vb*{\xi}}(\vb{x}_0,\vb{z}(s))$, which is $\C^2$ on the same interval.
    Applying the identity~\ref{eq:tangent-hessian} on the common tangent plane $\vb{v}^\perp$ and expanding the cost differences gives
    \[
        \left\langle\nabla^2_{f^{ij}}u^{ik}(\vb{x}_0)\vb*{\xi},\vb*{\xi}\right\rangle
        = h(0)-h(\lambda)-\lambda\qty(h(0)-h(1))
        = (1-\lambda)h(0)+\lambda h(1)-h(\lambda).
    \]
    The second divided difference of $h$ at the distinct nodes $0$, $1$ and $\lambda$ is
    \[
        h[0,1,\lambda]
        = \frac{h(0)}{\lambda}-\frac{h(1)}{\lambda-1}+\frac{h(\lambda)}{\lambda(\lambda-1)}
        = \frac{(\lambda-1)h(0)-\lambda h(1)+h(\lambda)}{\lambda(\lambda-1)},
    \]
    so $\left\langle\nabla^2_{f^{ij}}u^{ik}(\vb{x}_0)\vb*{\xi},\vb*{\xi}\right\rangle = -\lambda(\lambda-1)\,h[0,1,\lambda]$.
    By the mean value theorem for divided differences, there is $\bar{s}$ between the smallest and the largest of $0$, $1$ and $\lambda$ such that $h[0,1,\lambda]=\tfrac12 h''(\bar{s})$, which gives the claimed formula.
\end{proof}

\begin{cor}[Definite tangencies]\label{cor:definite}
    If $c$ is an MTW cost satisfying the reversed \textup{A3}, every tangency in $\X$ is definite, hence admissible in dimension three and higher.
\end{cor}
\begin{proof}
    By Lemma~\ref{lem:hessian} and the inequality~\ref{eq:revA3}, the quadratic form $\vb*{\xi}\mapsto\langle\nabla^2_{f^{ij}}u^{ik}(\vb{x}_0)\vb*{\xi},\vb*{\xi}\rangle$ has the sign of $-\lambda(\lambda-1)$ at every non-zero $\vb*{\xi}\perp\vb{v}$, so it is definite.
\end{proof}

\begin{proof}[Proof of Corollary~\ref{cor:admissible}]
    In case~a, Corollary~\ref{cor:exclude}, part~1, shows that there is no tangency in $\X$.
    In case~b, Corollary~\ref{cor:definite} shows that every tangency in $\X$ is definite, hence admissible since the dimension is at least three.
    In both cases Theorem~\ref{thm:dgklnc} applies.
    Finally, Corollary~\ref{cor:exclude}, part~2, shows that under Loeper's condition every $c$-convex $\X$ with piecewise $\C^2$ boundary satisfies \textup{NC}, which proves the last assertion of part~a.
\end{proof}

\subsection{An example with the reversed inequality}

\begin{example}[A small ball]\label{ex:ball}
    Let the dimension be at least three, let $\Omega=\R^d$, let $\Y$ be the open unit ball, let $\X$ be the closed ball of radius $r$ about $\vb{0}$, and let
    \[
        c(\vb{x},\vb{y})=-\sqrt{1+\norm{\vb{x}-\vb{y}}^2}.
    \]
    If $r$ is small enough, the geometric hypotheses of Corollary~\ref{cor:admissible}, part~b, hold.

    To see that $c$ is an MTW cost for small $r$, note first that $c\in\C^\infty(\Omega\times\Y)$ and that $\nabla_{\vb{x}}c(\vb{x},\vb{y})=G(\vb{y}-\vb{x})$, where $G(\vb{a}):=\vb{a}/\sqrt{1+\norm{\vb{a}}^2}$.
    The map $G$ is a smooth diffeomorphism of $\R^d$ onto the open unit ball, with inverse $G^{-1}(\vb{q})=\vb{q}/\sqrt{1-\norm{\vb{q}}^2}$.
    Hence \ref{eq:twist} holds and $\nabla^2_{\vb{x}\vb{y}}c(\vb{x},\vb{y})=DG(\vb{y}-\vb{x})$ is non-singular everywhere.

    Now assume $r\leq\tfrac13$ and fix $\vb{x}\in\X$, so $\norm{\vb{x}}\leq r$.
    Since $-\nabla_{\vb{x}}c(\vb{x},\vb{y})=G(\vb{x}-\vb{y})$, every $\vb{q}\in\Y_{\vb{x}}$ is $G(\vb{x}-\vb{y})$ for some $\vb{y}\in\Y$, with $\norm{\vb{x}-\vb{y}}<\tfrac43$, and therefore
    \[
        \norm{\vb{q}}^2 = \frac{\norm{\vb{x}-\vb{y}}^2}{1+\norm{\vb{x}-\vb{y}}^2} < \frac{16}{25}.
    \]
    Thus $\Y_{\vb{x}}$ lies in the open ball $B(\vb{0},\tfrac45)$.
    A point $\vb{q}\in B(\vb{0},\tfrac45)$ belongs to $\Y_{\vb{x}}$ exactly when $\vb{y}:=\vb{x}-G^{-1}(\vb{q})$ satisfies $\norm{\vb{y}}^2<1$, that is,
    \[
        \norm{\frac{\vb{q}}{\sqrt{1-\norm{\vb{q}}^2}}-\vb{x}}^2 < 1.
    \]
    Multiplying by $1-\norm{\vb{q}}^2>0$ and rearranging writes this inequality as $\psi_{\vb{x}}(\vb{q})<1-\norm{\vb{x}}^2$, where
    \[
        \psi_{\vb{x}}(\vb{q}) := \qty(2-\norm{\vb{x}}^2)\norm{\vb{q}}^2 - 2\langle\vb{x},\vb{q}\rangle\sqrt{1-\norm{\vb{q}}^2}.
    \]
    On the closed ball $\bar{B}(\vb{0},\tfrac45)$ we have $1-\norm{\vb{q}}^2\geq\tfrac{9}{25}$, so $\vb{q}\mapsto\vb{q}\sqrt{1-\norm{\vb{q}}^2}$ is smooth there.
    Consequently the Hessian in $\vb{q}$ of $\langle\vb{x},\vb{q}\rangle\sqrt{1-\norm{\vb{q}}^2}$ has operator norm at most $M\norm{\vb{x}}$ on $B(\vb{0},\tfrac45)$, for a constant $M>0$ independent of $\vb{x}$.
    Because $2(2-\norm{\vb{x}}^2)\geq 3$ whenever $\norm{\vb{x}}\leq\tfrac13$, the Hessian
    \[
        \nabla^2\psi_{\vb{x}}(\vb{q}) = 2\qty(2-\norm{\vb{x}}^2)\Id - 2\nabla^2\qty(\langle\vb{x},\vb{q}\rangle\sqrt{1-\norm{\vb{q}}^2})
    \]
    is positive definite on $B(\vb{0},\tfrac45)$ whenever $r<\min\qty{\tfrac13,\tfrac{3}{2M}}$.
    Then $\psi_{\vb{x}}$ is convex on $B(\vb{0},\tfrac45)$, so its sublevel set $\Y_{\vb{x}}=\qty{\vb{q}\in B(\vb{0},\tfrac45) : \psi_{\vb{x}}(\vb{q})<1-\norm{\vb{x}}^2}$ is convex, and $c$ is an MTW cost.

    Condition~\ref{eq:revA3} holds because the cost is the negative of $\sqrt{1+\norm{\vb{x}-\vb{y}}^2}$, which satisfies \textup{A3}, as noted after Definition~\ref{def:a3}.

    For \textup{NC}, take a contact point $\vb{x}$ of a bisector $f_{\vb{y}\vb{z}}(t)$ with the sphere $\partial\X$.
    There the gradient of $u_{\vb{y}\vb{z}}$ is $\lambda\vu{n}$, with $\vu{n}$ the outward normal to $\partial\X$ and $\lambda\neq0$.
    The restricted Hessian $\nabla^2_{\partial\X}u_{\vb{y}\vb{z}}(\vb{x})$ is the restriction of $\nabla^2_{\vb{x}\vb{x}}c(\vb{x},\vb{y})-\nabla^2_{\vb{x}\vb{x}}c(\vb{x},\vb{z})-(\lambda/r)\,\Id$ to the tangent plane, where the last term comes from the curvature of the sphere.
    As $\nabla^2_{\vb{x}\vb{x}}c(\vb{x},\vb{y})$ is a smooth function of $\nabla_{\vb{x}}c(\vb{x},\vb{y})$, which stays in a compact convex subset of the open unit ball when $r\leq1$, there is a constant $C$ with
    \[
        \norm{\nabla^2_{\vb{x}\vb{x}}c(\vb{x},\vb{y})-\nabla^2_{\vb{x}\vb{x}}c(\vb{x},\vb{z})}\leq C\abs{\lambda}.
    \]
    So every contact point is definite, hence admissible, when $r<1/C$.
\end{example}

\section{Convexity in charts without boundary smoothness}\label{sec:classical}
Under Loeper's condition, Corollary~\ref{cor:exclude} already deals with $c$-convex domains whose boundary is piecewise $\C^2$.
To prove Theorem~\ref{thm:main} for arbitrary $c$-convex domains we work in the chart of one seed.
There we can describe the boundary by signed distance even at a corner.

Proposition~\ref{prop:squeeze} and Lemma~\ref{lem:angle} keep the normals apart.
Lemma~\ref{lem:area} controls the area of each boundary and Lemma~\ref{lem:slices} controls the size of each intersection of two level sets.
In Lemma~\ref{lem:product} we integrate over these levels to bound the overlap.
We then return to the original coordinates.

\subsection{Normals and signed distance}\label{sec:coarea}

For $\vb{a},\vb{b}\in\R^d$ we set
\[
    \norm{\vb{a}\wedge\vb{b}}:=\qty(\norm{\vb{a}}^2\norm{\vb{b}}^2-\langle\vb{a},\vb{b}\rangle^2)^{1/2}.
\]
For unit vectors this is the sine of the angle between them, so $\norm{\vb{a}\wedge\vb{b}}\geq\tau$ means $\langle\vb{a},\vb{b}\rangle^2\leq1-\tau^2$.
In general $\norm{\vb{a}\wedge\vb{b}}\leq\norm{\vb{a}}\,\norm{\vb{b}}$.
These are the only properties of the wedge product we use.
For a compact convex set $K\subset\R^d$ and $\tau\in(0,1]$, the \emph{singular set} of \cite{Kitagawa:2019} is
\[
    \mathrm{Sing}(K,\tau):=\qty{\vb{p}\in\partial K:\text{there exist unit } \vb{a},\vb{b}\in N_K(\vb{p}) \text{ with } \langle\vb{a},\vb{b}\rangle^2\leq1-\tau^2},
\]
the set of boundary points of $K$ with two unit normals whose wedge product has norm at least $\tau$.
By \cite[Proposition~3.3]{Kitagawa:2019}, $\H^{d-2}(\mathrm{Sing}(K,\tau))\leq C(d,\diam K)/\tau$, where $C(d,\diam K)$ depends only on $d$ and $\diam K$.

Throughout this section we fix $i\in\qty{1,\dots,N}$ and let $R$ be the diameter of $\hat\X_i$.
When $\X$ is $c$-convex, $\hat\X_i$ is convex, and $\Phi_i$ is Lipschitz on it with constant $L_{\Phi_i}:=\max_{\hat\X_i}\norm{D\Phi_i}$.
For $\vb{p}\in\R^d$, a \emph{nearest point} of $\vb{p}$ on $\partial\hat\X_i$ is a point $\bar{\vb{p}}\in\partial\hat\X_i$ with $\norm{\vb{p}-\bar{\vb{p}}}=\dist(\vb{p},\partial\hat\X_i)$, which exists because $\partial\hat\X_i$ is closed.

\begin{lemma}[Signed distance]\label{lem:distance}
    Let $\X$ be $c$-convex and let $\hat u^{i0}$ be the signed distance to $\hat\X_i$, negative inside.
    For every $\vb{p}\in\R^d$,
    \[
        \hat u^{i0}(\vb{p})=\max_{\vu{n}\in S^{d-1}}\,\min_{\vb{q}\in\hat\X_i}\langle\vu{n},\vb{p}-\vb{q}\rangle,
    \]
    and when $\vb{p}\in\hat\X_i$ the maximum is attained at every unit normal to $\hat\X_i$ at a nearest point of $\vb{p}$ on $\partial\hat\X_i$.
    The function $\hat u^{i0}$ is convex and $1$-Lipschitz, and $\hat\X_i$ is its zero sublevel set.
    At a point $\vb{p}$ of the interior of $\hat\X_i$ where it is differentiable, $\vb{p}$ has exactly one nearest point $\bar{\vb{p}}$ on $\partial\hat\X_i$, and $\nabla\hat u^{i0}(\vb{p})=(\vb{p}-\bar{\vb{p}})/\hat u^{i0}(\vb{p})$ is a unit normal to $\hat\X_i$ at $\bar{\vb{p}}$.
\end{lemma}
\begin{proof}
    For each unit vector $\vu{n}$, the inner minimum is the signed distance from $\vb{p}$ to the supporting plane with outward normal $\vu{n}$.
    Indeed, minimising over $\vb{q}$ amounts to maximising $\langle\vu{n},\vb{q}\rangle$ on $\hat\X_i$.
    We show that one supporting plane gives equality with the signed distance to the set.

    If $\vb{p}\notin\hat\X_i$, let $\bar{\vb{p}}$ be a point of $\hat\X_i$ nearest to $\vb{p}$, so that $\hat u^{i0}(\vb{p})=\norm{\vb{p}-\bar{\vb{p}}}>0$.
    Taking $\vb{q}=\bar{\vb{p}}$ shows that the minimum is at most $\norm{\vb{p}-\bar{\vb{p}}}$ for every unit vector.
    For $\vb{q}\in\hat\X_i$ and $s\in(0,1]$ the point $\bar{\vb{p}}+s(\vb{q}-\bar{\vb{p}})$ lies in the convex set $\hat\X_i$, so it is at least as far from $\vb{p}$ as $\bar{\vb{p}}$.
    Expanding the squared distances and letting $s\to0$ gives $\langle\vb{p}-\bar{\vb{p}},\vb{q}-\bar{\vb{p}}\rangle\leq0$, so $\vb{p}-\bar{\vb{p}}$ is a normal to $\hat\X_i$ at $\bar{\vb{p}}$.
    For its unit vector $\vu{n}$ and every $\vb{q}\in\hat\X_i$ we get $\langle\vu{n},\vb{p}-\vb{q}\rangle=\norm{\vb{p}-\bar{\vb{p}}}+\langle\vu{n},\bar{\vb{p}}-\vb{q}\rangle\geq\norm{\vb{p}-\bar{\vb{p}}}$, which proves the formula at $\vb{p}$.

    Now let $\vb{p}\in\hat\X_i$ and put $r=\dist(\vb{p},\partial\hat\X_i)$.
    The closed ball of radius $r$ centred at $\vb{p}$ lies in $\hat\X_i$.
    Indeed, a segment from $\vb{p}$ to a point outside the set would cross the boundary before reaching that point.

    For any unit vector $\vu{n}$ the point $\vb{p}+r\vu{n}$ is therefore an allowed choice of $\vb{q}$.
    Substitution gives
    \[
        \min_{\vb{q}\in\hat\X_i}\langle\vu{n},\vb{p}-\vb{q}\rangle
        \leq\langle\vu{n},\vb{p}-(\vb{p}+r\vu{n})\rangle=-r.
    \]
    To attain this bound, take a nearest boundary point $\bar{\vb{p}}$ and any outward unit normal $\vu{n}$ there.
    The supporting plane touches the ball at $\bar{\vb{p}}$.
    For every $\vb{q}\in\hat\X_i$,
    \[
        \langle\vu{n},\vb{p}-\vb{q}\rangle
        =\langle\vu{n},\vb{p}-\bar{\vb{p}}\rangle
        +\langle\vu{n},\bar{\vb{p}}-\vb{q}\rangle
        \geq -r+0.
    \]
    Thus the maximum is $-r$.

    So $\hat u^{i0}$ is a maximum of affine functions with unit gradients, hence convex and $1$-Lipschitz, and it is non-positive exactly on $\hat\X_i$.

    Now let $\vb{p}$ be an interior point of $\hat\X_i$ at which $\hat u^{i0}$ is differentiable, so that $r>0$, and let $\vu{n}$ be a unit normal to $\hat\X_i$ at $\bar{\vb{p}}$, which exists by Section~\ref{sec:cells}.
    Since the maximum is attained at $\vu{n}$, every $\vb{p}'\in\R^d$ satisfies $\hat u^{i0}(\vb{p}')\geq\hat u^{i0}(\vb{p})+\langle\vu{n},\vb{p}'-\vb{p}\rangle$, and differentiability at $\vb{p}$ forces $\nabla\hat u^{i0}(\vb{p})=\vu{n}$.
    The closed ball of radius $r$ about $\vb{p}$ lies in $\hat\X_i$ and has $\bar{\vb{p}}$ on its boundary, so $\vu{n}$ is also a normal to this ball at $\bar{\vb{p}}$, which forces $\vu{n}=(\bar{\vb{p}}-\vb{p})/r$.
    Hence $\nabla\hat u^{i0}(\vb{p})=(\vb{p}-\bar{\vb{p}})/\hat u^{i0}(\vb{p})$ is a unit normal to $\hat\X_i$ at $\bar{\vb{p}}$, and $\bar{\vb{p}}=\vb{p}-\hat u^{i0}(\vb{p})\nabla\hat u^{i0}(\vb{p})$ is the only nearest point.
\end{proof}

\begin{lemma}[Uniform angle bound]\label{lem:angle}
    Assume the hypotheses of Theorem~\ref{thm:main}.
    For $j\in\qty{1,\dots,N}\smallsetminus\qty{i}$ and $\vb{p}\in\hat\X_i$ let $\vu{n}_j(\vb{p})$ be the unit vector along $\nabla\hat u^{ij}(\vb{p})$, and let $\vu{n}_0(\vb{p})$ be any unit normal to $\hat\X_i$ at a point of $\partial\hat\X_i$ nearest to $\vb{p}$.
    There are $r_0>0$ and $\tau\in(0,1]$ such that, for distinct $j,k\in\qty{0,\dots,N}\smallsetminus\qty{i}$ and every $\vb{p}$ in the set
    \[
        \hat\X_i\cap\qty{\abs{\hat u^{ij}}\leq r_0}\cap\qty{\abs{\hat u^{ik}}\leq r_0},
    \]
    every choice of these normals satisfies
    \[
        \norm{\vu{n}_j(\vb{p})\wedge\vu{n}_k(\vb{p})}\geq\tau.
    \]
\end{lemma}
\begin{proof}
    There are finitely many distinct pairs $j,k\in\qty{0,\dots,N}\smallsetminus\qty{i}$, so it is enough to find $r_0>0$ and $\tau\in(0,1]$ for one pair and then take the smallest values over all pairs.
    Suppose for contradiction that no such $r_0$ and $\tau$ exist.
    Then for every integer $n\geq 1$ the values $r_0=\tau=1/n$ fail.
    So there are points $\vb{p}_n\in\hat{\X}_i$ with $\abs{\hat u^{ij}(\vb{p}_n)}\leq 1/n$ and $\abs{\hat u^{ik}(\vb{p}_n)}\leq 1/n$, together with choices of unit normals $\vu{n}_{j,n}$ and $\vu{n}_{k,n}$ as in the statement satisfying $\norm{\vu{n}_{j,n}\wedge\vu{n}_{k,n}}<1/n$.

    By compactness we may pass to a subsequence, keeping the same notation, such that $\vb{p}_n\to\vb{p}\in\hat{\X}_i$.
    For each index $l\in\qty{j,k}$ other than $0$, the function $\hat u^{il}$ and its unit gradient $\vu{n}_l$ are continuous on $\hat{\X}_i$, so $\abs{\hat u^{il}(\vb{p}_n)}\leq 1/n$ implies $\vb{p}\in\hat f^{il}$ and $\vu{n}_{l,n}=\vu{n}_l(\vb{p}_n)\to\vu{n}_l(\vb{p})$.

    If both $j$ and $k$ are non-zero, then $\vb{p}\in\hat{\X}_i\cap\hat f^{ij}\cap\hat f^{ik}$, and passing to the limit in $\norm{\vu{n}_j(\vb{p}_n)\wedge\vu{n}_k(\vb{p}_n)}<1/n$ gives $\norm{\vu{n}_j(\vb{p})\wedge\vu{n}_k(\vb{p})}=0$.
    Thus $\nabla\hat u^{ij}(\vb{p})$ and $\nabla\hat u^{ik}(\vb{p})$ are parallel.
    Setting $\vb{x}:=\Phi_i(\vb{p})\in\X\cap f^{ij}\cap f^{ik}$, the chain rule $\nabla\hat u^{il}(\vb{p})=D\Phi_i(\vb{p})^T\nabla u^{il}(\vb{x})$ and the invertibility of $D\Phi_i(\vb{p})^T$ make $\nabla u^{ij}(\vb{x})$ and $\nabla u^{ik}(\vb{x})$ parallel, contradicting Proposition~\ref{prop:squeeze}, part~1.

    If one index is $0$, say $k=0$ by symmetry, then $j\neq 0$ and $\vb{p}\in\hat f^{ij}$.
    For each $n$, the vector $\vu{n}_{0,n}$ is a unit normal to $\hat{\X}_i$ at a nearest point $\bar{\vb{p}}_n\in\partial\hat{\X}_i$ to $\vb{p}_n$.
    Passing to a further subsequence, $\vu{n}_{0,n}$ converges to a unit vector $\vu{n}$.
    Because $\norm{\bar{\vb{p}}_n-\vb{p}_n}=\abs{\hat u^{i0}(\vb{p}_n)}\leq 1/n$, we also have $\bar{\vb{p}}_n\to\vb{p}$.
    Since $\partial\hat{\X}_i$ is closed, $\vb{p}\in\partial\hat{\X}_i$, and limits of normals are normals by Section~\ref{sec:cells}, so $\vu{n}\in N_{\hat{\X}_i}(\vb{p})$.

    Passing to the limit in $\norm{\vu{n}_j(\vb{p}_n)\wedge\vu{n}_{0,n}}<1/n$ gives $\norm{\vu{n}_j(\vb{p})\wedge\vu{n}}=0$, hence $\vu{n}=\pm\vu{n}_j(\vb{p})$.
    Since $N_{\hat{\X}_i}(\vb{p})$ is a cone, it then contains $\nabla\hat u^{ij}(\vb{p})$ or $-\nabla\hat u^{ij}(\vb{p})$, and since $\vb{p}\in\partial\hat\X_i\cap\hat f^{ij}$ this contradicts Proposition~\ref{prop:squeeze}, part~2.
\end{proof}

\subsection{Areas of boundaries and slices}
We first bound the area of a single boundary.
We then use the angle bound to control the size of the intersection of two level sets.

\begin{lemma}[Boundary area]\label{lem:area}
    Let $K\subset\R^d$ be a non-empty closed convex set contained in a closed ball $B$ of radius $r$.
    Then $\H^{d-1}(\partial K)\leq\H^{d-1}(\partial B)=d\,\omega_dr^{d-1}$, where $\omega_d$ is the volume of the unit ball.
\end{lemma}
\begin{proof}
    Let $\pi_K:\R^d\to K$ be the nearest-point map.
    It is $1$-Lipschitz, as in the proof of \cite[Proposition~3.3]{Kitagawa:2019}.
    We show that every point of $\partial K$ is the image under $\pi_K$ of a point of $\partial B$, that is, $\partial K\subseteq\pi_K(\partial B)$.
    The Lipschitz bound of Section~\ref{sec:notation}, with $s=d-1$ and Lipschitz constant $1$, then gives
    \[
        \H^{d-1}(\partial K)\leq\H^{d-1}\qty(\pi_K(\partial B))\leq\H^{d-1}(\partial B).
    \]

    Let $\vb{p}\in\partial K$, and let $\vu{n}$ be a unit normal to $K$ at $\vb{p}$, which exists by Section~\ref{sec:cells}.
    By the definition of a normal, $\langle\vu{n},\vb{p}'-\vb{p}\rangle\leq0$ for every $\vb{p}'\in K$.
    So for $t\geq0$ and $\vb{p}'\in K$,
    \[
        \norm{\vb{p}+t\vu{n}-\vb{p}'}^2 =\norm{\vb{p}-\vb{p}'}^2+2t\langle\vu{n},\vb{p}-\vb{p}'\rangle+t^2\geq t^2.
    \]
    No point of $K$ is closer to $\vb{p}+t\vu{n}$ than $\vb{p}$ itself, which is at distance $t$, so $\pi_K(\vb{p}+t\vu{n})=\vb{p}$ for every $t\geq0$.
    The ray $t\mapsto\vb{p}+t\vu{n}$ starts at $\vb{p}\in B$ and is unbounded, so it crosses $\partial B$ at some point $\vb{b}$.
    Then $\pi_K(\vb{b})=\vb{p}$, so $\vb{p}\in\pi_K(\partial B)$.
\end{proof}

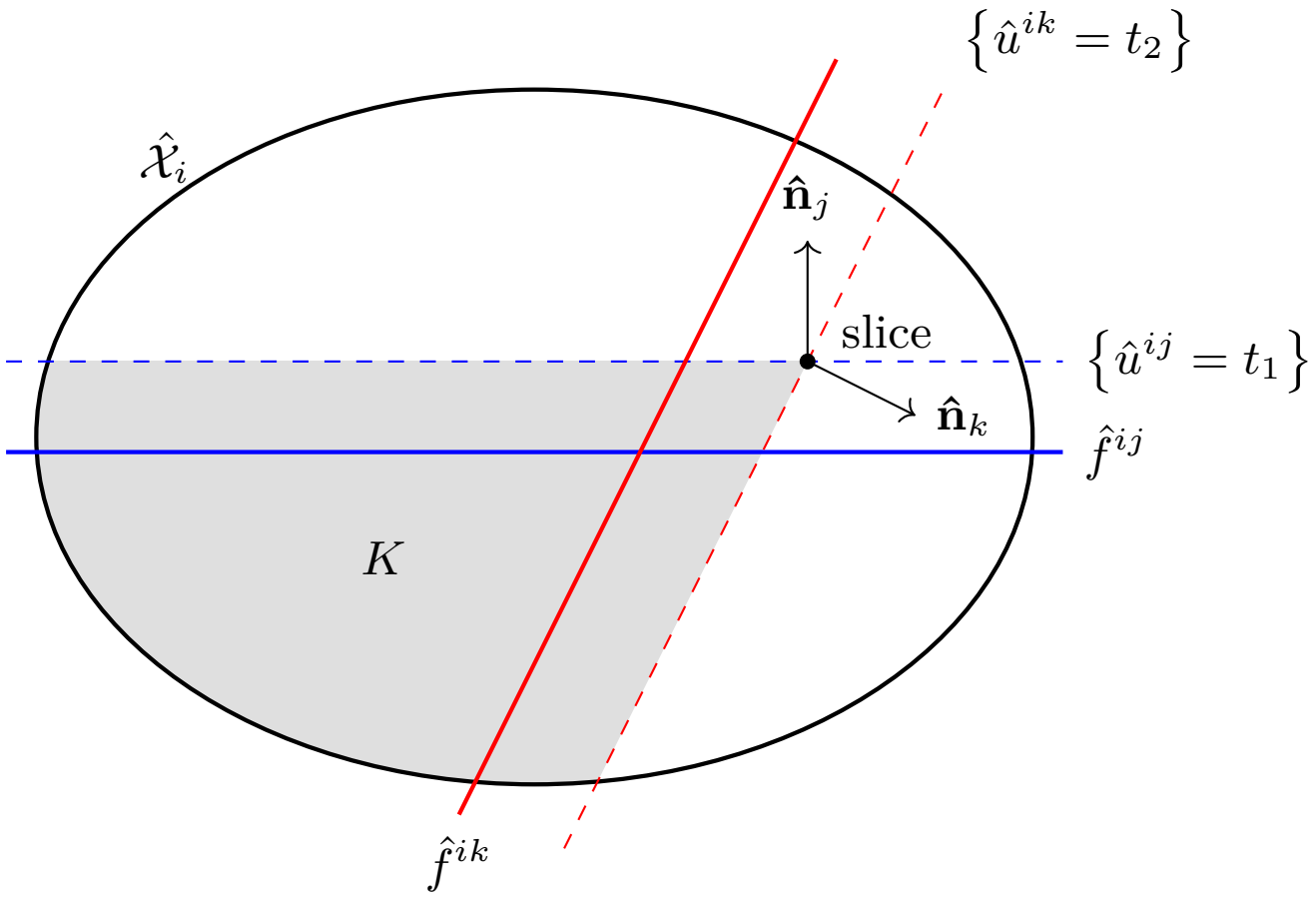
\begin{figure}[ht]
\centering
\begin{tikzpicture}[font=\footnotesize]
  \begin{scope}
    \clip (0,0) ellipse (3.3cm and 2.3cm);
    \clip (-4,-3) rectangle (5,0.5);
    \clip (-4,-3.224) -- (-0.053,-3.224) -- (2.947,2.776) -- (-4,2.776) -- cycle;
    \fill[gray!25] (-4,-3) rectangle (5,3);
  \end{scope}
  \draw[thick] (0,0) ellipse (3.3cm and 2.3cm);
  \node at (-2.45,1.85) {$\hat{\X}_i$};
  \node at (-1,-0.8) {$K$};
  \draw[blue, thick] (-3.5,-0.1) -- (3.5,-0.1) node[right, black] {$\hat f^{ij}$};
  \draw[blue, dashed] (-3.5,0.5) -- (3.5,0.5) node[right, black] {$\qty{\hat u^{ij}=t_1}$};
  \draw[red, thick] (2,2.5) -- (-0.5,-2.5) node[below, black] {$\hat f^{ik}$};
  \draw[red, dashed] (0.197,-2.724) -- (2.697,2.276) node[above right, black] {$\qty{\hat u^{ik}=t_2}$};
  \fill (1.809,0.5) circle (1.5pt);
  \node[right] at (1.9,0.7) {slice};
  \draw[->] (1.809,0.5) -- (1.809,1.3) node[above] {$\vu{n}_j$};
  \draw[->] (1.809,0.5) -- (2.524,0.142) node[right] {$\vu{n}_k$};
\end{tikzpicture}
\caption{The slice of Lemma~\ref{lem:slices} for the quadratic cost in dimension two, with $t_1,t_2>0$.
Here the faces are straight and the slice is a single point.
The shaded region is the convex set $K$ of the proof of Lemma~\ref{lem:slices}.
At every point of the slice the vectors $\vu{n}_j$ and $\vu{n}_k$ are both normals to $K$, and Lemma~\ref{lem:angle} keeps them at an angle bounded below.
So the slice lies among the corners of $K$, and \cite[Proposition~3.3]{Kitagawa:2019} bounds the size of that set.}
\label{fig:slices}
\end{figure}

\begin{lemma}[Size of a slice]\label{lem:slices}
    Assume the hypotheses of Theorem~\ref{thm:main}.
    For distinct $j,k\in\qty{0,\dots,N}\smallsetminus\qty{i}$ and $t_1,t_2\in[-r_0,r_0]$, the slice
    \[
        \hat\X_i\cap\qty{\hat u^{ij}=t_1}\cap\qty{\hat u^{ik}=t_2}
    \]
    has $\H^{d-2}$-measure at most $C(d)R^{d-2}/\tau$.
\end{lemma}
\begin{proof}
    Figure~\ref{fig:slices} illustrates the argument.
    Set
    \[
        K:=\hat{\X}_i\cap\qty{\hat u^{ij}\leq t_1}\cap\qty{\hat u^{ik}\leq t_2}.
    \]
    Both sublevel sets are convex, by Lemma~\ref{lem:cells}, part~1, for non-zero indices and Lemma~\ref{lem:distance} for the index $0$, and they are closed in the chart domain $\X_{\vb{z}^i}$ by continuity, so $K$ is compact and convex with $\diam K\leq R$.
    If $K$ is empty the slice is empty and there is nothing to prove.

    Fix a point $\vb{p}$ in the slice.
    We show that for each of the two indices $j$ and $k$, a valid choice of the unit normal in Lemma~\ref{lem:angle} lies in $N_K(\vb{p})$.
    For a non-zero index, say $j\neq 0$, Lemma~\ref{lem:cells}, part~1, makes $\vu{n}_j(\vb{p})$ a unit normal to $\qty{\hat u^{ij}\leq t_1}$ at $\vb{p}$, and hence a normal to the convex subset $K$ at $\vb{p}$.

    Suppose now that one index is $0$, say $j=0$, and let $\vu{n}_0$ be a unit normal to $\hat\X_i$ at a nearest point of $\vb{p}$ on $\partial\hat\X_i$.
    Since $\vb{p}\in\hat\X_i$, Lemma~\ref{lem:distance} says that the maximum giving $\hat u^{i0}(\vb{p})$ is attained at $\vu{n}_0$, so every $\vb{p}'\in K$ satisfies
    \[
        \langle\vu{n}_0,\vb{p}'-\vb{p}\rangle\leq\hat u^{i0}(\vb{p}')-\hat u^{i0}(\vb{p})\leq t_1-t_1=0.
    \]
    Hence $\vu{n}_0\in N_K(\vb{p})$ in this case as well.

    Since $\abs{t_1},\abs{t_2}\leq r_0$, Lemma~\ref{lem:angle} shows that these two unit normals in $N_K(\vb{p})$ satisfy $\langle\vu{n}_j,\vu{n}_k\rangle^2\leq 1-\tau^2$.
    Having a non-zero normal forces $\vb{p}\in\partial K$, so the slice lies in $\mathrm{Sing}(K,\tau)$.

    Set $C(d):=\max\qty{C(d,1),1}$, where $C(d,1)$ is the constant of Section~\ref{sec:coarea}.
    If $K$ is a single point, then $\H^{d-2}(K)$ is $0$ when $d\geq 3$ and $1$ when $d=2$, so the bound holds because $\tau\in(0,1]$.
    Otherwise $\diam K>0$, and the rescaled set $K/\diam K$ has diameter $1$.
    Normal cones do not change under positive scaling, so $\mathrm{Sing}(K/\diam K,\tau)=\mathrm{Sing}(K,\tau)/\diam K$.
    By the scaling of Hausdorff measure \cite[Theorem~2.2(iv)]{EvansGariepy:2015}, and since $d\geq 2$ and $\diam K\leq R$,
    \[
        \H^{d-2}\qty(\mathrm{Sing}(K,\tau))
        = (\diam K)^{d-2}\,\H^{d-2}\qty(\mathrm{Sing}(K/\diam K,\tau))
        \leq \frac{C(d)}{\tau}R^{d-2},
    \]
    which proves the lemma.
\end{proof}

\subsection{The product estimate by coarea}
The angle bound gives a lower bound for the Jacobian.
The preceding lemma gives an upper bound for the size of each slice.

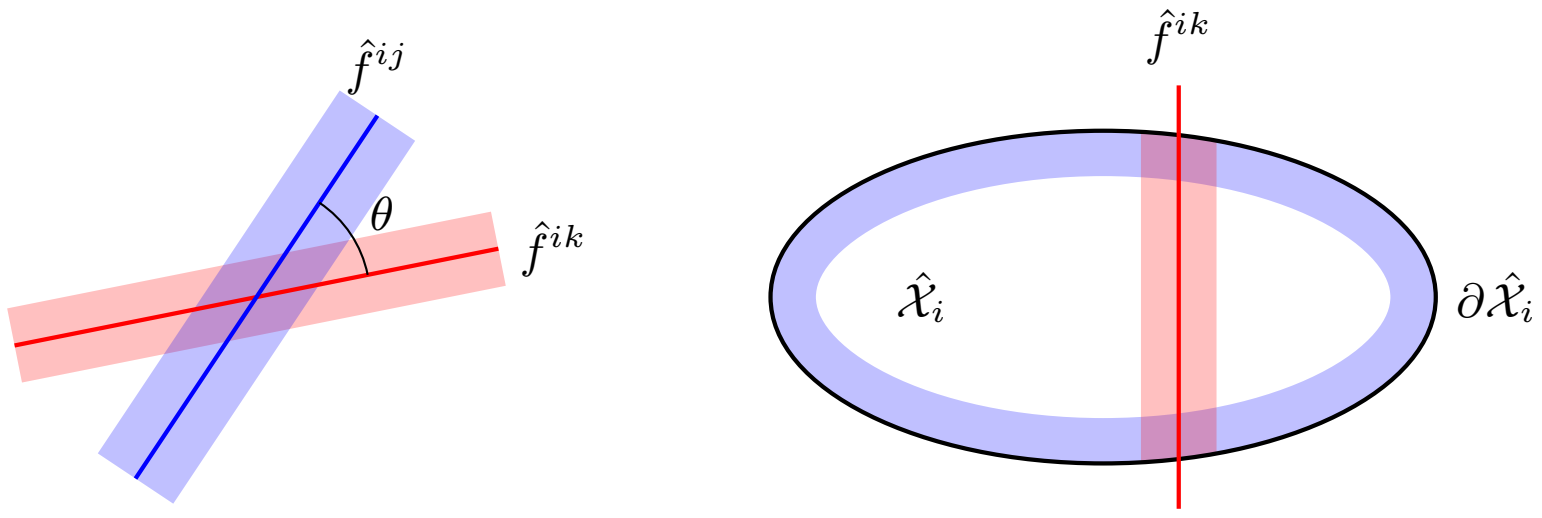
\begin{figure}[ht]
    \centering
    \begin{tikzpicture}[font=\footnotesize]
      \draw[red,  line width=5mm, draw opacity=0.25] (-1.6,-0.32) -- (1.6,0.32);
      \draw[blue, line width=6mm, draw opacity=0.25] (-0.8,-1.2) -- (0.8,1.2);
      \draw[red,  thick] (-1.6,-0.32) -- (1.6,0.32) node[right, black] {$\hat f^{ik}$};
      \draw[blue, thick] (-0.8,-1.2) -- (0.8,1.2) node[above, black] {$\hat f^{ij}$};
      \draw (11.3:0.75) arc[start angle=11.3, end angle=56.3, radius=0.75];
      \node at (33.8:1.0) {$\theta$};
      \begin{scope}[xshift=5.6cm]
        \begin{scope}
          \clip (0,0) ellipse (2.2cm and 1.1cm);
          \draw[blue, line width=6mm, draw opacity=0.25] (0,0) ellipse (2.2cm and 1.1cm);
          \draw[red,  line width=5mm, draw opacity=0.25] (0.5,-1.4) -- (0.5,1.4);
        \end{scope}
        \draw[thick] (0,0) ellipse (2.2cm and 1.1cm);
        \draw[red, thick] (0.5,-1.4) -- (0.5,1.4) node[above, black] {$\hat f^{ik}$};
        \node at (-1.2,0) {$\hat{\X}_i$};
        \node[right] at (2.2,0) {$\partial\hat{\X}_i$};
      \end{scope}
    \end{tikzpicture}
    \caption{The overlap in Lemma~\ref{lem:product} for the quadratic cost in dimension two.
    The band about $\hat f^{ik}$ is $\qty{\abs{\hat u^{ik}}\leq a}$ and the other band is $\qty{\abs{\hat u^{ij}}\leq b}$.
    On the left both gradients have unit length, so the parallelogram has area $4ab/\sin\theta$.
    On the right $j=0$ and the boundary band lies within distance $b$ of the boundary inside $\hat\X_i$.}
    \label{fig:overlap}
\end{figure}

\begin{lemma}[Overlap in a chart]\label{lem:product}
    Assume the hypotheses of Theorem~\ref{thm:main}.
    There is $C$ such that for distinct $j,k\in\qty{0,\dots,N}\smallsetminus\qty{i}$ and $a,b\in(0,r_0]$,
    \[
        \L^d\qty(\hat\X_i\cap\qty{\abs{\hat u^{ik}}\leq a}\cap\qty{\abs{\hat u^{ij}}\leq b})\leq C\,ab.
    \]
\end{lemma}
\begin{proof}
    Figure~\ref{fig:overlap} shows the set of the lemma for the quadratic cost.
    Let $A:=\hat{\X}_i\cap\qty{\abs{\hat u^{ik}}\leq a}\cap\qty{\abs{\hat u^{ij}}\leq b}$, and consider the map $\Psi:=(\hat u^{ik},\hat u^{ij})$ on $\hat{\X}_i$.
    Each component $\hat u^{il}$ is Lipschitz on the compact convex set $\hat{\X}_i$, by Lemma~\ref{lem:distance} when $l=0$ and because $\hat u^{il}$ is $\C^1$ on $\X_{\vb{z}^i}\supset\hat{\X}_i$ when $l\neq 0$.
    Extending $\Psi$ to a Lipschitz map on $\R^d$ as in Section~\ref{sec:notation} does not alter $\Psi$ or its derivatives on $\mathrm{int}\hat{\X}_i$.
    By Lemma~\ref{lem:area} the boundary of $\hat\X_i$ has zero volume.
    Thus almost every point of $A$ is an interior point where $\Psi$ is differentiable by Rademacher's theorem.
    At these points the two-dimensional Jacobian of $\Psi$ is
    \[
        J\Psi=\sqrt{\det\qty(D\Psi\,D\Psi^T)}
        =\norm{\nabla\hat u^{ik}\wedge\nabla\hat u^{ij}}.
    \]
    It is the area of the parallelogram spanned by the two gradients.
    The level sets of $\Psi$ in $A$ are the slices in Lemma~\ref{lem:slices}, so the coarea formula \cite[Theorem~3.10]{EvansGariepy:2015} gives
    \[
        \int_A J\Psi\,\dd\L^d
        =\int_{[-a,a]\times[-b,b]}\H^{d-2}\qty(\hat\X_i\cap\qty{\hat u^{ik}=t_1}\cap\qty{\hat u^{ij}=t_2})\,\dd t_1\,\dd t_2.
    \]
    For every $l\in\qty{1,\dots,N}\smallsetminus\qty{i}$, the gradient $\nabla\hat u^{il}=D\Phi_i^T(\nabla u^{il}\circ\Phi_i)$ is continuous and non-vanishing on the compact set $\hat{\X}_i$ by \ref{eq:twist} and the invertibility of $D\Phi_i$, so
    \[
        \gamma := \min\qty{1,\ \min_{l\in\qty{1,\dots,N}\smallsetminus\qty{i}}\min_{\vb{p}'\in\hat{\X}_i}\norm{\nabla\hat u^{il}(\vb{p}')}} > 0.
    \]
    Fix a point $\vb{p}\in A\cap\mathrm{int}\hat{\X}_i$ where $\Psi$ is differentiable.
    If one index is zero, Lemma~\ref{lem:distance} gives $\norm{\nabla\hat u^{i0}(\vb{p})}=1$.
    In either case both component gradients have norm at least $\gamma$.
    Because $a,b\leq r_0$, Lemma~\ref{lem:angle} applies at $\vb{p}$ and yields
    \[
        J\Psi(\vb{p}) = \norm{\nabla\hat u^{ik}(\vb{p})}\,\norm{\nabla\hat u^{ij}(\vb{p})}\,\norm{\vu{n}_k(\vb{p})\wedge\vu{n}_j(\vb{p})} \geq \gamma^2\tau.
    \]

    On the right-hand side, Lemma~\ref{lem:slices} bounds the integrand by $C(d)R^{d-2}/\tau$ for all $(t_1,t_2)\in[-a,a]\times[-b,b]\subseteq[-r_0,r_0]^2$.
    Substituting both bounds gives $\gamma^2\tau\,\L^d(A)\leq 4C(d)R^{d-2}ab/\tau$, so the estimate holds with $C:=4C(d)R^{d-2}/(\gamma^2\tau^2)$.
\end{proof}

\subsection{Return to the original coordinates}

\begin{proof}[Proof of Theorem~\ref{thm:main}]
    Property~1 holds by assumption.

    \emph{Property~2.}
    Fix $i\neq k$.
    By \ref{eq:twist}, $\nabla u^{ik}(\vb{x})=\nabla_{\vb{x}}c(\vb{x},\vb{z}^i)-\nabla_{\vb{x}}c(\vb{x},\vb{z}^k)$ is non-zero for every $\vb{x}\in\X$.
    The function $\vb{x}\mapsto\norm{\nabla u^{ik}(\vb{x})}$ is continuous and positive on the compact set $\X$, so it has a positive minimum.
    The smallest $\eta$ of these minima over the finitely many pairs $i\neq k$ is positive, and property~2 holds because $\X\cap f^{ik}\subset\X$.

    \emph{Property~4.}
    Fix $i$, use the notation of Section~\ref{sec:coarea}, and let $j\in\qty{1,\dots,N}\smallsetminus\qty{i}$.
    Since $\Phi_i$ maps $\hat{\X}_i\cap\hat f^{ij}$ onto $\X\cap f^{ij}$, the Lipschitz bound of Section~\ref{sec:notation} gives
    \[
        \H^{d-1}(\X\cap f^{ij}) \leq L_{\Phi_i}^{d-1}\H^{d-1}\qty(\hat{\X}_i\cap\hat f^{ij}).
    \]
    By Lemma~\ref{lem:cells}, part~1, every point of $\hat{\X}_i\cap\hat f^{ij}$ is a boundary point of the compact convex set $\hat{\X}_i\cap\hat S^{ij}$.
    As this set lies in a closed ball of radius $R$, Lemma~\ref{lem:area} gives $\H^{d-1}(\X\cap f^{ij})\leq d\,\omega_d L_{\Phi_i}^{d-1}R^{d-1}$.
    For $j=0$ we have $\X\cap f^{i0}=\partial\X=\Phi_i(\partial\hat{\X}_i)$, and Lemma~\ref{lem:area} applies to $\hat{\X}_i$ itself.
    Taking the largest of these constants over the finitely many $i$ gives property~4.

    \emph{Properties~\ref{eq:3a} and~\ref{eq:3b}.}
    Fix $i\in\qty{1,\dots,N}$ and choose $\eps[0]>0$ with $\N_{\eps[0]}(\X)\subset\Omega$.
    Since $\Phi_i^{-1}$ is $\C^1$ on $\Omega$ and $\X\subset\Omega$ is compact, $\Phi_i^{-1}$ is Lipschitz on $\X$ with some constant $L_{\Phi_i^{-1}}$.
    Set
    \[
        L:=\max\qty{L_{\Phi_i^{-1}},\ \max_{l\in\qty{1,\dots,N}\smallsetminus\qty{i}}\max_{\vb{x}\in\N_{\eps[0]}(\X)}\norm{\nabla u^{il}(\vb{x})}}.
    \]
    We claim that for every $l\in\qty{0,\dots,N}\smallsetminus\qty{i}$ and every $\eps\in(0,\eps[0])$,
    \[
        \Phi_i^{-1}\qty(\X\cap\N_{\eps}(f^{il})) \subseteq \hat{\X}_i\cap\qty{\abs{\hat u^{il}}\leq L\eps}.
    \]
    When $l\neq 0$, let $\vb{x}\in\X\cap\N_{\eps}(f^{il})$ and choose a sequence $\vb{x}_n\in f^{il}$ with $\norm{\vb{x}-\vb{x}_n}\to\dist(\vb{x},f^{il})\leq\eps$.
    For large $n$ we have $\norm{\vb{x}-\vb{x}_n}<\eps[0]$, so the segment between $\vb{x}$ and $\vb{x}_n$ lies in $\N_{\eps[0]}(\X)$.
    Since $u^{il}(\vb{x}_n)=0$, the mean value theorem gives $\abs{u^{il}(\vb{x})}\leq L\norm{\vb{x}-\vb{x}_n}$.
    Letting $n\to\infty$ gives $\abs{u^{il}(\vb{x})}\leq L\eps$, and applying $\Phi_i^{-1}$ yields the claim for $l\neq 0$.
    When $l=0$, let $\vb{x}\in\X\cap\N_{\eps}(\partial\X)$ and choose a nearest point $\bar{\vb{x}}\in\partial\X$ to $\vb{x}$, so $\norm{\vb{x}-\bar{\vb{x}}}\leq\eps$.
    Both points lie in $\X$ and $\Phi_i^{-1}(\bar{\vb{x}})\in\partial\hat{\X}_i$, so
    \[
        \abs{\hat u^{i0}\qty(\Phi_i^{-1}(\vb{x}))}
        = \dist\qty(\Phi_i^{-1}(\vb{x}),\partial\hat{\X}_i)
        \leq \norm{\Phi_i^{-1}(\vb{x})-\Phi_i^{-1}(\bar{\vb{x}})}
        \leq L_{\Phi_i^{-1}}\norm{\vb{x}-\bar{\vb{x}}}
        \leq L\eps,
    \]
    which gives the claim for $l=0$.

    Shrink $\eps[0]$ so that $L\eps[0]\leq r_0$, and let $j,k\in\qty{0,\dots,N}\smallsetminus\qty{i}$ be distinct and $\eps[1],\eps[2]\in(0,\eps[0])$.
    Since $\Phi_i$ is a bijection, intersecting the two inclusions yields
    \[
        \Phi_i^{-1}\qty(\X\cap\N_{\eps[1]}(f^{ik})\cap\N_{\eps[2]}(f^{ij}))
        \subseteq \hat{\X}_i\cap\qty{\abs{\hat u^{ik}}\leq L\eps[1]}\cap\qty{\abs{\hat u^{ij}}\leq L\eps[2]}.
    \]
    Because $\Phi_i$ is $L_{\Phi_i}$-Lipschitz on $\hat{\X}_i$ and $L\eps[1],L\eps[2]\leq r_0$, the Lipschitz bound of Section~\ref{sec:notation} with $s=d$ and Lemma~\ref{lem:product} give
    \[
        \L^d\qty(\X\cap\N_{\eps[1]}(f^{ik})\cap\N_{\eps[2]}(f^{ij}))
        \leq C L_{\Phi_i}^d L^2\eps[1]\eps[2],
    \]
    which proves~\ref{eq:3a} for both interior pairs and boundary pairs at once.

    For~\ref{eq:3b}, fix distinct $j,k\in\qty{0,\dots,N}\smallsetminus\qty{i}$.
    As $\eps\downarrow 0$, the sets $\X\cap f^{ik}\cap\N_{\eps}(f^{ij})$ decrease to $\X\cap f^{ik}\cap f^{ij}$, because $f^{ij}$ is relatively closed in $\Omega\supseteq\X$ when $j\neq 0$ and $f^{i0}=\partial\X$ is closed.
    By property~4 these sets have finite $\H^{d-1}$-measure, so
    \[
        \lim_{\eps\to 0}\H^{d-1}\qty(\X\cap f^{ik}\cap\N_{\eps}(f^{ij}))
        = \H^{d-1}\qty(\X\cap f^{ik}\cap f^{ij}).
    \]
    For every $l\in\qty{0,\dots,N}\smallsetminus\qty{i}$ we have $\Phi_i^{-1}(\X\cap f^{il})=\hat{\X}_i\cap\qty{\hat u^{il}=0}$, including $l=0$ where $\hat{\X}_i\cap\qty{\hat u^{i0}=0}=\partial\hat{\X}_i=\hat f^{i0}$.
    Hence $\X\cap f^{ik}\cap f^{ij}$ is the image under $\Phi_i$ of the slice $\hat{\X}_i\cap\qty{\hat u^{ik}=0}\cap\qty{\hat u^{ij}=0}$.
    By the Lipschitz bound of Section~\ref{sec:notation} and Lemma~\ref{lem:slices} with $t_1=t_2=0$, its $\H^{d-2}$-measure is at most $L_{\Phi_i}^{d-2}C(d)R^{d-2}/\tau<\infty$.
    A set of finite $\H^{d-2}$-measure has zero $\H^{d-1}$-measure \cite[Lemma~2.2(i)]{EvansGariepy:2015}.
    This proves~\ref{eq:3b}, and with it Theorem~\ref{thm:main}.
\end{proof}

\section{Differentiation in the weights and the seeds}\label{sec:regularity}
Bourne and Roper \cite[Lemma~2.4]{BourneRoper:2015} differentiate cell masses for the quadratic cost.
For general costs, de Gournay, Kahn and Lebrat \cite[Lemmas~1 and~2]{deGournay:2019} treat differentiation of cell integrals and continuity of face integrals.
We prove the formula without the product bound~\ref{eq:3a} so that we can also use it in Example~\ref{ex:saddle}.

\begin{lemma}[Differentiating a cell integral]\label{lem:movement}
    Assume \ref{eq:twist} and properties~\ref{eq:3b} and~4 of Definition~\ref{def:dgkl} on an open set of parameters, allowing some weights or seed coordinates to remain fixed.
    Let $\mu$ be bounded and continuous in $\mathrm{int}\,\X$.
    Let $a$ be $\C^1$ in position and parameters near the product of $\X$ with this set.
    The cell integral is $\C^1$ with derivative in each free coordinate $b$ given by
    \begin{equation}\label{eq:motion}
        \partial_b\int_{L^i_c}a\,\dd\mu
        =\int_{L^i_c}\partial_b a\,\dd\mu
        -\sum_{j\ne i}\int_{F^{ij}}a\mu\,
        \frac{\partial_b u^{ij}}{\norm{\nabla u^{ij}}}\,\dd\H^{d-1}.
    \end{equation}
\end{lemma}
\begin{proof}
    Extend the density by zero outside $\mathrm{int}\,\X$, which leaves the measure unchanged by property~4.
    In the difference quotient vary $a$ first and then each factor of $\prod_{j\ne i}\mathbf{1}_{\{u^{ij}\leq0\}}$ in turn.
    Dominated convergence gives the volume term.

    For the $j$th factor use a partition of unity near the compact set $\X\cap f^{ij}$.
    By \ref{eq:twist} and the implicit function theorem, finitely many cylinders suffice in which $\partial_s u^{ij}>0$ and the bisector is a graph $s=q(\vb{p},\vb*{w},\vb{z})$ in orthogonal coordinates.
    We can take fixed bounded bases and bounded first derivatives of $q$ for all nearby parameters.
    On the compact remainder the sign of $u^{ij}$ stays fixed.

    An increment $h$ in $b$ gives an oriented integral in $s$ between the two graphs.
    By~\ref{eq:3b} the old graph meets $\partial\X$ and the other bisectors in $\X$ over a null set of the base.
    Elsewhere the density vanishes locally or is continuous with all remaining indicators constant between the graphs for small $h$.
    This holds at both old and new parameter values.

    The interval has length at most $C\abs{h}$, so the quotient is bounded.
    The signed length divided by $h$ tends to $\partial_b q$.
    Dominated convergence gives the face term since
    \[
        \partial_b q=-\frac{\partial_b u^{ij}}{\partial_s u^{ij}},
        \qquad
        \frac{\dd\H^{d-1}}{\norm{\nabla u^{ij}}}
        =\frac{\dd\vb{p}}{\partial_s u^{ij}}.
    \]
    On the same bases the face integrands converge off the same null sets as the parameters vary.
    Dominated convergence gives continuity of the face terms and, since ties have zero volume, of the volume term.
\end{proof}

\begin{proof}[Proof of Corollary~\ref{cor:c2}]
    Cell volumes vary continuously by dominated convergence since the minimising index is locally constant away from ties.
    Hence all volumes remain above $m_0/2$ nearby.

    In Theorem~\ref{thm:dgklnc} admissibility of tangencies also persists.
    Otherwise take configurations converging to the given one, each with an inadmissible tangency.
    By compactness we may fix the three indices and pass to a subsequence of tangencies converging in $\X$.
    The limiting gradients are parallel and non-zero by continuity and \ref{eq:twist}.
    In fixed graph coordinates for $f^{ij}$ the restricted Hessians of $u^{ik}$ converge by the implicit function theorem.
    The limiting tangency is admissible, so two eigenvalues have the same strict sign at the limit and hence nearby, a contradiction.

    The remaining geometric hypotheses concern only the cost and domain, so the dGKL conditions hold nearby.
    In Theorem~\ref{thm:main} the Lipschitz boundary assertion follows from the convexity of $\hat\X_1$ and \cite[Lemma~5.2]{Kitagawa:2019}.
    Apply Lemma~\ref{lem:movement} with $a=1$ and then with each component of $\nabla_{\vb{y}}c(\vb{x},\vb{z}^i)$.
    The first derivatives of $\K$ in Section~\ref{sec:intro} are therefore $\C^1$.
\end{proof}

\section{Sharpness}\label{sec:sharp}
We first show that each signature excluded by NC can lead to failure of the estimates, even for the quadratic cost.
We then give a family of contacts with the same signature and different overlap rates.
The rate at which the surfaces separate in the remaining directions decides whether the estimate holds in this family.

For pairs of bisectors we prove the planar assertion of Theorem~\ref{thm:sharp} by placing three seeds on a $c$-segment.
We end with a three-dimensional example where the boundary satisfies NC and a single saddle tangency causes the overlap bound to fail.

\subsection{Boundary contacts for the quadratic cost}

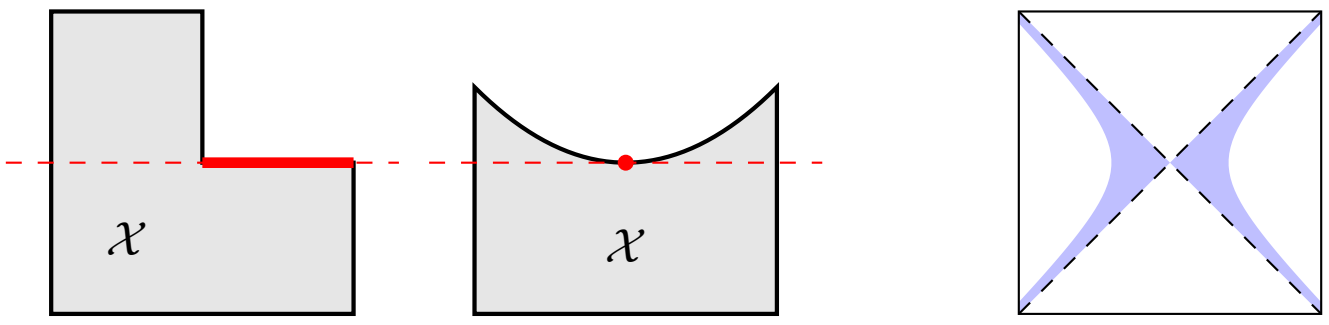
\begin{figure}[ht]
\centering
\begin{tikzpicture}[font=\footnotesize]
  \begin{scope}
    \fill[gray!20] (0,0) -- (2,0) -- (2,1) -- (1,1) -- (1,2) -- (0,2) -- cycle;
    \draw[thick] (0,0) -- (2,0) -- (2,1) -- (1,1) -- (1,2) -- (0,2) -- cycle;
    \draw[red,dashed] (-0.3,1) -- (2.3,1);
    \draw[red,line width=2pt] (1,1) -- (2,1);
    \node at (0.5,0.5) {$\X$};
  \end{scope}
  \begin{scope}[shift={(3.8,0)}]
    \fill[gray!20] (-1,0) -- (1,0) -- plot[domain=1:-1,samples=40] (\x,{1+0.5*\x*\x}) -- cycle;
    \draw[thick] (-1,0) -- (1,0) -- plot[domain=1:-1,samples=40] (\x,{1+0.5*\x*\x}) -- cycle;
    \draw[red,dashed] (-1.3,1) -- (1.3,1);
    \fill[red] (0,1) circle (1.5pt);
    \node at (0,0.45) {$\X$};
  \end{scope}
  \begin{scope}[shift={(7.4,1)}]
    \begin{scope}
      \clip (-1,-1) rectangle (1,1);
      \fill[blue!25] plot[domain=-1:1,samples=50] ({sqrt(\x*\x+0.15)},\x) -- (1,1) -- (0,0) -- (1,-1) -- cycle;
      \fill[blue!25] plot[domain=-1:1,samples=50] ({-sqrt(\x*\x+0.15)},\x) -- (-1,1) -- (0,0) -- (-1,-1) -- cycle;
    \end{scope}
    \draw (-1,-1) rectangle (1,1);
    \draw[dashed] (-1,-1) -- (1,1);
    \draw[dashed] (-1,1) -- (1,-1);
  \end{scope}
\end{tikzpicture}
\caption{The sections of Proposition~\ref{prop:sharp} at height $1$.
On the left the bisector contains a boundary segment and the section length jumps.
In the middle it touches the top at one point and the length drops like the square root of the increase in height.
On the right we look down on the saddle.
Raising the bisector by $\delta$ removes the shaded set $0\leq x_1^2-x_2^2<2\delta$ from the section.}
\label{fig:sharp}
\end{figure}

The three examples share one idea, illustrated in Figure~\ref{fig:sharp}.
With two seeds one above the other, the bisector between the two cells is a horizontal plane, and moving the weights moves this plane up and down.
The second derivatives of $\K$ in the weights are then, up to sign and a constant factor, the area of the horizontal section of $\X$ at the height of the plane.

\begin{lemma}[Horizontal sections]\label{lem:slice}
    Let $c$ be the quadratic cost and $\mu$ the uniform probability measure on $\X$.
    Take two seeds with $\vb{z}^2-\vb{z}^1=\vb{e}_d$.
    Then the bisector is the horizontal hyperplane at height
    \[
        t=w^1-w^2+\tfrac12\qty(\norm{\vb{z}^2}^2-\norm{\vb{z}^1}^2).
    \]
    Let $A(t)$ denote the area of the horizontal section of $\X$ at height $t$.
    Wherever $A$ is continuous, the Hessian in the weights is
    \[
        \nabla^2_{\vb*{w}}\K=\mu A(t)
        \begin{pmatrix}-1&1\\1&-1\end{pmatrix}.
    \]
    Wherever $A$ jumps, $\K$ is not twice differentiable in the weights.
\end{lemma}
\begin{proof}
    For the quadratic cost, $u^{12}(\vb{x}) = x_d-t$ with $t$ as above.
    So the bisector $f^{12}$ is the horizontal hyperplane $\qty{x_d=t}$, and the cell of $\vb{z}^2$ is $\X\cap\qty{x_d\geq t}$.
    By Fubini's theorem its mass is $\mu\int_t^\infty A(s)\,\dd s$, where $\mu$ denotes the constant density.
    Its derivative in $t$ is $-\mu A(t)$ at points of continuity and fails to exist at a jump.
    The formula follows since the masses sum to one and $\partial_{w^1}t=1=-\partial_{w^2}t$.
\end{proof}

\begin{prop}[Three boundary examples]\label{prop:sharp}
    With the notation of Lemma~\ref{lem:slice}, \textup{NC} fails in each case below, and so do the dGKL conditions, through \ref{eq:3b} in case~\textup{a} and through \ref{eq:3a} in cases~\textup{b} and~\textup{c}.
    \begin{enumerate}
        \item[a.] \emph{A degenerate contact.}
        Here $d\geq 2$ and
        \[
            \X = \qty{\vb{x}\in\R^d : (x_1,x_d)\in[0,2]\times[0,1]\cup[0,1]\times[1,2],\ 0\leq x_2,\dots,x_{d-1}\leq 1},
        \]
        where the last condition is void if $d=2$.
        The section area $A$ jumps at height $1$, so $\K$ is not twice differentiable in the weights there.
        \item[b.] \emph{A definite contact in dimension two.}
        Here $d=2$ and
        \[
            \X = \qty{\vb{x}\in\R^2 : \abs{x_1}\leq 1,\ 0\leq x_2\leq 1+\tfrac12 x_1^2}.
        \]
        For $0<\delta\leq\tfrac12$ we have $A(1)-A(1+\delta)=2\sqrt{2\delta}$, so the Hessian of $\K$ in the weights is continuous but not H\"older continuous with any exponent above $\tfrac12$.
        \item[c.] \emph{An indefinite contact in dimension three.}
        Here $d=3$ and
        \[
            \X = \qty{\vb{x}\in\R^3 : \abs{x_1},\abs{x_2}\leq 1,\ 0\leq x_3\leq 1+\tfrac12\qty(x_1^2-x_2^2)}.
        \]
        For $0<\delta\leq\tfrac12$ we have
        \[
            A(1)-A(1+\delta)\geq\frac{\delta}{2}\log\frac{1}{2\delta},
        \]
        so the Hessian of $\K$ in the weights is continuous but not Lipschitz.
    \end{enumerate}
\end{prop}
\begin{proof}
    In each case we choose the weights so that $t=1$, placing the bisector $f^{12}$ at $\qty{x_d=1}$.
    Since $\X$ has points on both sides of $\qty{x_d=1}$, this bisector splits $\X$ and both cells have positive volume.

    \emph{a.} The bisector $\qty{x_d=1}$ contains the piece $\X\cap\qty{x_d=1,\ x_1\geq 1}$ of $\partial\X$.
    On this piece $u^{12}$ is constant, so its restricted Hessian vanishes and every point of the piece is a degenerate contact point.
    Hence \textup{NC} fails.
    Moreover $A(t)=2$ for $0\leq t\leq 1$ and $A(t)=1$ for $1<t\leq 2$, so $A$ jumps at $t=1$.
    Since $[1,2]\times[0,1]^{d-2}\times\qty{1}$ lies in $\X\cap f^{12}\cap\partial\X$, with the factor $[0,1]^{d-2}$ omitted when $d=2$, we have
    \[
        \H^{d-1}\qty(\X\cap f^{12}\cap\N_{\eps}(\partial\X))\geq 1 \qquad\text{for every }\eps>0,
    \]
    so property~\ref{eq:3b} fails.

    \emph{b.} The bisector $\qty{x_2=1}$ touches the top of $\X$ at $(0,1)$, where $u^{12}$ restricts to $\tfrac12 x_1^2$ with Hessian $1$.
    Thus $(0,1)$ is a definite contact point in dimension two, so \textup{NC} fails.
    We have $A(t)=2$ for $0\leq t\leq 1$, while for $0<\delta\leq\tfrac12$ the section at height $1+\delta$ is $\qty{x_1\in[-1,1] : \tfrac12 x_1^2\geq\delta}$, of length $2-2\sqrt{2\delta}$.
    This gives $A(1)-A(1+\delta)=2\sqrt{2\delta}$, and $A$ is continuous near $1$.

    For $0<\eps\leq 1$, let $\vb{x}=(x_1,x_2)$ satisfy $\abs{x_1}\leq\sqrt{\eps}$ and $1-\tfrac12\eps\leq x_2\leq 1$.
    Then $\vb{x}\in\X$ and $\abs{x_2-1}\leq\tfrac12\eps<\eps$, so $\vb{x}\in\N_{\eps}(f^{12})$.
    The point $(x_1,1+\tfrac12 x_1^2)$ lies on $\partial\X$ at vertical distance at most $\eps$ from $\vb{x}$, so $\vb{x}\in\N_{\eps}(\partial\X)$.
    This rectangle has area $\eps^{3/2}$, giving
    \[
        \L^2\qty(\X\cap\N_{\eps}(f^{12})\cap\N_{\eps}(\partial\X))\geq \eps^{3/2},
    \]
    which cannot be bounded by $C\eps^2$ as $\eps\to 0$.
    Hence property~\ref{eq:3a} fails.

    \emph{c.} The bisector $\qty{x_3=1}$ touches the top of $\X$ at $(0,0,1)$, where $u^{12}$ restricts to $\tfrac12(x_1^2-x_2^2)$.
    Thus $(0,0,1)$ is an indefinite contact point in dimension three, so \textup{NC} fails.
    Near height $1$, the section of $\X$ at height $t$ is the set of $(x_1,x_2)\in[-1,1]^2$ with $x_1^2-x_2^2\geq2(t-1)$, and each level set of $x_1^2-x_2^2$ is $\L^2$-null, so $A$ is continuous near $1$.
    For $0<\delta\leq\tfrac12$,
    \[
        A(1)-A(1+\delta) = \L^2\qty(\qty{(x_1,x_2)\in[-1,1]^2 : 0\leq x_1^2-x_2^2<2\delta}).
    \]
    For each $x_1\in[\sqrt{2\delta},1]$, this set contains every $x_2$ with $\sqrt{x_1^2-2\delta}<x_2\leq x_1$, an interval of length
    \[
        x_1-\sqrt{x_1^2-2\delta} = \frac{2\delta}{x_1+\sqrt{x_1^2-2\delta}}\geq\frac{\delta}{x_1}.
    \]
    Integrating over $x_1\in[\sqrt{2\delta},1]$ gives
    \[
        A(1)-A(1+\delta)\geq\int_{\sqrt{2\delta}}^{1}\frac{\delta}{x_1}\,\dd x_1 = \frac{\delta}{2}\log\frac{1}{2\delta}.
    \]

    For $0<\eps\leq 1$, take the product of the horizontal set $\qty{(x_1,x_2)\in[-1,1]^2 : 0\leq x_1^2-x_2^2<\eps}$ with the vertical interval $[1-\tfrac12\eps,1]$.
    Every point $\vb{x}=(x_1,x_2,x_3)$ in this product lies in $\X$ and satisfies $\abs{x_3-1}\leq\tfrac12\eps<\eps$, so $\vb{x}\in\N_{\eps}(f^{12})$.
    Its vertical distance to the boundary point $(x_1,x_2,1+\tfrac12(x_1^2-x_2^2))\in\partial\X$ is less than $\eps$, so $\vb{x}\in\N_{\eps}(\partial\X)$.
    Since the horizontal set has area $A(1)-A(1+\tfrac12\eps)$, the bound just proved with $\delta=\tfrac12\eps$ yields
    \[
        \L^3\qty(\X\cap\N_{\eps}(f^{12})\cap\N_{\eps}(\partial\X))
        \geq \frac{\eps}{2}\qty(A(1)-A\qty(1+\tfrac12\eps))
        \geq \frac{\eps^2}{8}\log\frac{1}{\eps},
    \]
    which cannot be bounded by $C\eps^2$ as $\eps\to 0$.
    Hence property~\ref{eq:3a} fails.
\end{proof}

Cases~b and~c extend to every higher dimension, like case~a, by taking the product with a unit cube in extra coordinates placed before the vertical coordinate $x_d$.
The horizontal sections of the product are the products of those of $\X$ with the cube, so they have the same area $A(t)$, and the sets used in the proofs of cases~b and~c become their products with the cube, with the same volume.
So \textup{NC} and \ref{eq:3a} fail as before, and the Hessian of $\K$ in the weights has the same regularity.

The contact points become the products of the old ones with the cube, and at each of them the restricted Hessian is that of case~b or~c bordered by zeros.
In dimension $d$ the product of case~b therefore has a contact point with one positive and $d-2$ zero eigenvalues, and the product of case~c one with one positive, one negative and $d-3$ zero eigenvalues.
Exchanging the two seeds negates the restricted Hessian, which turns the positive eigenvalue of case~b into a negative one.
Together with case~a, where the restricted Hessian vanishes, these examples realise every signature with at most one positive and at most one negative eigenvalue.

This proves the boundary assertion of Theorem~\ref{thm:sharp}.
No further signature can be admitted on the strength of the restricted Hessian alone.

\subsection{What the signature leaves undecided}
In the rank-one example of Proposition~\ref{prop:sharp}, part~b, taking a product with a cube leaves the gap between the surfaces unchanged in the extra directions.
What if the gap grows in those directions, but too slowly for the Hessian to detect it?

The proof of Lemma~\ref{lem:local} gives a way to answer this question.
Write the two tangent surfaces as graphs over their common tangent plane.
For the local overlap bound it suffices that the part of the base where the vertical gap is at most $h$ has measure at most $Ch$ for small $h>0$.
Indeed, bounded slopes imply that a point within distances $s$ and $t$ of the two graphs projects to a point where the gap is at most $C(s+t)$.
Each vertical section of the overlap has length at most $C\min\{s,t\}$, and $(s+t)\min\{s,t\}\leq2st$.

\begin{example}[A family of rank-one contacts]\label{ex:quartic}
    Take the quadratic cost on $\R^4$ and, for $p,q>2$, let
    \[
        \X=\qty{\vb{x}\in[-1,1]^3\times\R:
        0\leq x_4\leq1+x_1^2+\abs{x_2}^p+\abs{x_3}^q}.
    \]
    The bisector $x_4=1$ splits $\X$ and touches the upper graph above the origin.
    Its restricted Hessian has rank one, so NC fails for every $p,q$.
    We claim that the dGKL conditions hold for every configuration with positive cell volumes if and only if
    \[
        \frac12+\frac1p+\frac1q\geq1.
    \]

    No splitting hyperplane is tangent to the bottom or to a vertical side.
    On the upper graph the Hessian of the height function is diagonal with entries
    \[
        2,\qquad p(p-1)\abs{x_2}^{p-2},\qquad q(q-1)\abs{x_3}^{q-2}.
    \]
    At a contact the restricted cost difference has this Hessian up to a non-zero factor in these coordinates.
    Thus all contacts are admissible except those above points $(a,0,0)$.

    At each exceptional point the vertical gap from the tangent plane is
    \[
        (x_1-a)^2+\abs{x_2}^p+\abs{x_3}^q.
    \]
    Where the gap is at most $h$, the three coordinates range over intervals of lengths at most $2\sqrt h$, $2h^{1/p}$ and $2h^{1/q}$.
    The volume of this part of the base is therefore at most $8h^{1/2+1/p+1/q}$, independently of $a$.

    If the sum of the exponents is at least one, this gives the required linear bound for $0<h\leq1$.
    Each exceptional plane meets the upper graph at a single point, so this contact contributes zero area to~\ref{eq:3b}.
    The local estimates of Section~\ref{sec:local} apply at the other boundary intersections, and Proposition~\ref{prop:squeeze} rules out tangencies between bisectors.
    The finite cover in the proof of Theorem~\ref{thm:dgklnc} gives the estimates for each fixed configuration.

    Conversely, take seeds $\vb{0}$ and $2\vb{e}_4$ with equal weights.
    Their bisector is $x_4=1$ and both cells have positive volume.
    For $0<h<1$ consider the box
    \[
        x_1^2\leq h/3,\qquad \abs{x_2}^p\leq h/3,\qquad
        \abs{x_3}^q\leq h/3,\qquad 1-h\leq x_4\leq1.
    \]
    It lies in $\X$, within distance $h$ of the bisector and $2h$ of the upper graph.
    Its volume is $8h(h/3)^{1/2+1/p+1/q}$.
    If the sum of the exponents is less than one, the ratio of this volume to $h^2$ tends to infinity, contradicting~\ref{eq:3a}.
\end{example}

For $p=q=4$ the estimate holds at the threshold.
Changing only $q$ to $6$ makes it fail without changing the signature.
One calculation thus treats every exceptional contact in this family.

\subsection{Why the weak condition is necessary in the plane}
We turn to the second assertion of Theorem~\ref{thm:sharp}.
In dimension two a tangency between bisectors at an interior point forces the overlap of their neighbourhoods to be too large.
The issue is to construct such a tangency while keeping all three cells of positive area.

\begin{prop}[A planar tangency]\label{prop:planar}
    Let $d=2$ and let $c$ be an MTW cost.
    If \textup{A3w} fails at some point of $\X\times\Y$, then there is a configuration of three seeds whose cells have positive volume, at which the two bisectors of the middle cell are tangent at an interior point of $\X$ and \ref{eq:3a} fails.
\end{prop}
\begin{proof}
    The idea is to place three seeds on a $c$-segment along which \textup{A3w} fails, so that the two bisectors of the middle cell are tangent at a point $\vb{x}_0$ and separate from each other only quadratically.
    Their $\eps$-neighbourhoods then overlap on a set of area of order $\eps^{3/2}$, which is much larger than the bound $C\eps^2$ required by~\ref{eq:3a}.

    Since $\X$ is the closure of its interior, continuity lets us choose a point of failure with $\vb{x}_0\in\mathrm{int}\,\X$.
    Parametrise the corresponding $c$-segment by the line
    \[
        -\nabla_{\vb{x}}c(\vb{x}_0,\vb{z}(s))=\vb{q}_0+s\vb{v},
        \qquad \norm{\vb{v}}=1,
    \]
    taking $s=0$ at the point of failure.
    For a unit vector $\vb*{\xi}\perp\vb{v}$ and some $\beta>0$ we then have
    \[
        \dv[2]{s}c_{\vb*{\xi}\vb*{\xi}}(\vb{x}_0,\vb{z}(s))>2\beta
    \]
    on a small interval $[-r,r]$ by continuity.

    Take the seeds at $s_1=-r$, $s_2=0$ and $s_3=r$, so $\vb{z}^j=\vb{z}(s_j)$.
    Choose $w^j=c(\vb{x}_0,\vb{z}^j)$ so that all three weighted costs agree at $\vb{x}_0$.
    Since $\nabla_{\vb{x}}c(\vb{x}_0,\vb{z}(s))=-(\vb{q}_0+s\vb{v})$, the normals of the two bisectors at $\vb{x}_0$ are
    \[
        \nabla u^{2j}(\vb{x}_0)=s_j\vb{v}\qquad\text{for }j=1,3,
    \]
    so the two bisectors are tangent at $\vb{x}_0$.
    We use orthogonal coordinates $(x_1,x_2)$ centred at $\vb{x}_0$, with $\vb{e}_1 = \vb*{\xi}$ and $\vb{e}_2 = \vb{v}$.

    We first check that all three cells have positive volume.
    Let
    \[
        2\kappa := \eval{\dv{s}c_{\vb*{\xi}\vb*{\xi}}(\vb{x}_0,\vb{z}(s))}_{s=0},
    \]
    and consider the parabola $x_2=\kappa x_1^2$.
    Since $\nabla u^{2j}(\vb{x}_0)=s_j\vb{v}$, $\vb*{\xi}\perp\vb{v}$ and $\norm{\vb{v}}=1$, a Taylor expansion at $\vb{x}_0$ gives, for $j=1,3$,
    \[
        u^{2j}(x_1,\kappa x_1^2) = \frac{x_1^2}{2}\qty(c_{\vb*{\xi}\vb*{\xi}}(\vb{x}_0,\vb{z}(0)) - c_{\vb*{\xi}\vb*{\xi}}(\vb{x}_0,\vb{z}(s_j)) + 2\kappa s_j) + O(x_1^3).
    \]
    By Taylor's theorem in $s$ and the lower bound $2\beta$ on the second derivative, the bracket is at most $-\beta s_j^2=-\beta r^2$.
    So $u^{2j}(x_1,\kappa x_1^2)\leq-\tfrac12\beta r^2x_1^2+O(x_1^3)$, which is negative for small $x_1\neq0$.
    Since $\vb{x}_0\in\mathrm{int}\X$, the point $(x_1,\kappa x_1^2)$ then lies in the interior of $\X\cap S^{21}\cap S^{23}$, and the cell $L^2_c$ contains a neighbourhood of it.
    Along the normal direction,
    \[
        u^{23}(0,x_2) = rx_2 + O(x_2^2),\qquad u^{21}(0,x_2) = -rx_2 + O(x_2^2),\qquad u^{13}(0,x_2) = 2rx_2 + O(x_2^2).
    \]
    So $(0,x_2)$ lies in the interior of $L^3_c$ for small $x_2>0$, and in the interior of $L^1_c$ for small $x_2<0$.
    Hence all three cells have positive volume.

    We now show that \ref{eq:3a} fails for $i=2$, $j=1$ and $k=3$.
    Near $\vb{0}$ both bisectors are graphs $x_2 = \varphi_\pm(x_1)$, with $\varphi_\pm(0) = \varphi'_\pm(0) = 0$.
    So there is $\Lambda>0$ with $\abs{\varphi_\pm(x_1)}\leq \Lambda x_1^2$ near $0$.
    For small $\eps>0$, every point of the rectangle $\qty{\abs{x_1}\leq\sqrt{\eps/(2\Lambda)},\ \abs{x_2}\leq\eps/2}$ lies in $\X$, since $\vb{x}_0\in\mathrm{int}\X$, and within vertical distance $\eps$ of both graphs.
    So the rectangle lies in $\X\cap\N_{\eps}(f^{21})\cap\N_{\eps}(f^{23})$.
    Its area is $\sqrt{2/\Lambda}\,\eps^{3/2}$, which is not bounded by $C\eps^2$ as $\eps\to0$.
\end{proof}

This proves the second assertion of Theorem~\ref{thm:sharp}.
The middle cell has positive area despite the two opposite normals at the tangency.
Proposition~\ref{prop:squeeze} excludes this configuration under Loeper's condition.

\subsection{A saddle tangency in dimension three}

In dimension three the boundary can satisfy NC while a tangency between bisectors spoils the overlap estimate.
The same small region that makes the overlap too large also prevents the weight Hessian from being Lipschitz.

\begin{example}[A saddle between three cells]\label{ex:saddle}
    Let $\Omega=\R^3$, $\Y=\R^2\times(-2,2)$ and
    \[
        c(\vb{x},\vb{y})=-\langle\vb{x},\vb{y}\rangle+\tfrac12y_3^2\qty(x_1^2-x_2^2).
    \]
    Take the closed ball $\X$ of radius $0<r<\tfrac14$ centred at the origin, with the uniform probability measure $\mu$.
    The seeds are $-\vb{e}_3$, $\vb{0}$ and $\vb{e}_3$ in this order, all with zero weights.

    \emph{The three cells.}
    Put $\vb{x}'=(x_1,x_2)$ and $Q(\vb{x}')=x_1^2-x_2^2$.
    The three costs are
    \[
        x_3+\tfrac12 Q(\vb{x}'),\qquad 0,\qquad -x_3+\tfrac12 Q(\vb{x}').
    \]
    The middle cell therefore consists of the points of $\X$ where $\abs{x_3}\leq Q(\vb{x}')/2$.
    Where $Q>0$ this gives a layer of thickness $Q$ before clipping to the ball.
    Where $Q<0$ the two outer cells meet directly on $x_3=0$.
    Figure~\ref{fig:saddle} shows both situations.

    Each seed is the unique minimiser somewhere in the interior of the ball.
    For the first and third take $(0,0,-r/2)$ and $(0,0,r/2)$ respectively.
    For the middle seed take $(r/2,0,0)$.
    Thus all three cells have positive volume.

    The bisectors $f^{21}$ and $f^{23}$ are the graphs $x_3=-Q/2$ and $x_3=Q/2$.
    Their tangent planes agree only at the origin since $\nabla Q$ vanishes only there.
    On $f^{21}$ the function $u^{23}$ equals $-Q$, so its restricted Hessian at the tangency has eigenvalues $-2$ and $2$.

\begin{figure}[htbp]
    \centering
    \begin{tikzpicture}[font=\small,>=Stealth,line join=round]
        \begin{scope}
            \node at (0,1.98) {$x_2=0$};
            \fill[cellblue!12] (-2.05,1.5) rectangle (2.05,0);
            \fill[cellgold!13] (-2.05,-1.5) rectangle (2.05,0);
            \fill[cellgreen!18] plot[domain=-2.05:2.05,samples=61] (\x,{.265*\x*\x})
                -- plot[domain=2.05:-2.05,samples=61] (\x,{-.265*\x*\x}) -- cycle;
            \draw[thin,gray,dashed] (-2.05,0)--(2.05,0);
            \draw[cellblue,thick] plot[domain=-2.05:2.05,samples=61] (\x,{.265*\x*\x});
            \draw[cellgold,thick] plot[domain=-2.05:2.05,samples=61] (\x,{-.265*\x*\x});
            \draw[gray] (-2.05,-1.5) rectangle (2.05,1.5);
            \node at (0,.94) {$L_c^3$};
            \node at (0,-.94) {$L_c^1$};
            \node[fill=cellgreen!18,inner sep=.8pt] at (1.55,0) {$L_c^2$};
            \fill (0,0) circle(1.6pt);
            \node[left] at (-2.05,1.31) {$x_3$};
            \node[below] at (1.84,-1.5) {$x_1$};
        \end{scope}
        \begin{scope}[xshift=5.28cm]
            \node at (0,1.98) {$x_1=0$};
            \fill[cellblue!12] (-2.05,1.5) rectangle (2.05,0);
            \fill[cellgold!13] (-2.05,-1.5) rectangle (2.05,0);
            \draw[cellgold,densely dashed] plot[domain=-2.05:2.05,samples=61] (\x,{.265*\x*\x});
            \draw[cellblue,densely dashed] plot[domain=-2.05:2.05,samples=61] (\x,{-.265*\x*\x});
            \draw[gray] (-2.05,-1.5) rectangle (2.05,1.5);
            \draw[cellgreen,very thick] (-2.05,0)--(2.05,0);
            \node at (0,.94) {$L_c^3$};
            \node at (0,-.94) {$L_c^1$};
            \node[cellgreen,above] at (1.59,0) {$F^{13}$};
            \fill (0,0) circle(1.6pt);
            \node[left] at (-2.05,1.31) {$x_3$};
            \node[below] at (1.84,-1.5) {$x_2$};
        \end{scope}
        \begin{scope}[xshift=10.12cm]
            \node at (0,1.98) {$x_3=0$};
            \fill[cellgreen!16] (0,0) circle(1.5);
            \begin{scope}
                \clip (0,0) circle(1.5);
                \fill[white] (-1.6,1.6)--(0,0)--(-1.6,-1.6)--cycle;
                \fill[white] (1.6,1.6)--(0,0)--(1.6,-1.6)--cycle;
                \foreach \k in {-1,1}{
                    \fill[cellgold!48] (0,0)--({\k*1.6},1.6)
                    -- plot[domain=1.6:-1.6,samples=75] ({\k*sqrt(\x*\x+.24)},\x)
                    -- ({\k*1.6},-1.6)--cycle;
                    \draw[cellgold,thin] plot[domain=-1.6:1.6,samples=75] ({\k*sqrt(\x*\x+.24)},\x);
                    \draw[cellgreen] (-1.5,{-1.5*\k})--(1.5,{1.5*\k});
                }
            \end{scope}
            \draw[gray] (0,0) circle(1.5);
            \node[cellgreen] at (0,.92) {$F^{13}$};
            \node at (1.05,0) {$L_c^2$};
            \fill (0,0) circle(1.6pt);
        \end{scope}
    \end{tikzpicture}
    \caption{Two vertical sections near the tangency, with the vertical scale enlarged, and a view of the horizontal section from above.
    Solid curves separate cells and dashed curves are inactive parts of bisectors.
    In the first section cell $2$ lies between cells $1$ and $3$.
    In the second it meets them only at the origin.
    On the right the strips between the diagonals and the hyperbolas show the area gained by $F^{13}$ when $w^2$ decreases.}
    \label{fig:saddle}
\end{figure}
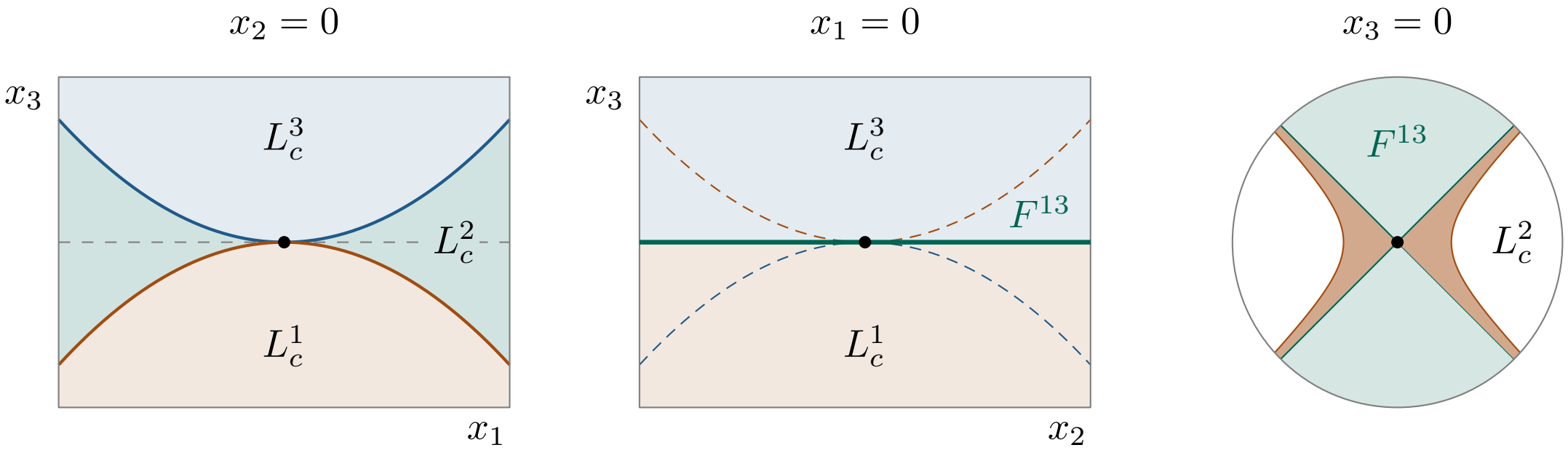

    \emph{The boundary.}
    We check that the other hypotheses of Theorem~\ref{thm:dgklnc} hold.
    The cost is smooth and
    \[
        -\nabla_{\vb{x}}c(\vb{x},\vb{y})=\qty(y_1-y_3^2x_1,\ y_2+y_3^2x_2,\ y_3).
    \]
    For fixed $\vb{x}$ this map has the inverse $\vb{q}\mapsto\qty(q_1+q_3^2x_1,\ q_2-q_3^2x_2,\ q_3)$ on $\R^2\times(-2,2)$, so \ref{eq:twist} holds and $\Y_{\vb{x}}=\R^2\times(-2,2)$ is convex.
    The mixed Hessian
    \[
        \nabla^2_{\vb{x}\vb{y}}c(\vb{x},\vb{y})=\begin{pmatrix}-1&0&2y_3x_1\\0&-1&-2y_3x_2\\0&0&-1\end{pmatrix}
    \]
    is triangular with determinant $-1$, so $c$ is an MTW cost.

    Let $\vb{x}$ be a contact point of a bisector $f_{\vb{y}\vb{z}}(t)$ with the sphere $\partial\X$.
    There the gradient of
    \[
        u_{\vb{y}\vb{z}}(\vb{x})=-\langle\vb{x},\vb{y}-\vb{z}\rangle+\tfrac12\qty(y_3^2-z_3^2)\qty(x_1^2-x_2^2)
    \]
    is $\lambda\vu{n}$, with $\vu{n}$ the outward normal to $\partial\X$ and $\lambda\neq0$ by \ref{eq:twist}, and its third component gives $\abs{\lambda}\geq\abs{y_3-z_3}$.
    The Hessian $(y_3^2-z_3^2)\mathrm{diag}(1,-1,0)$ of $u_{\vb{y}\vb{z}}$ has norm $\abs{y_3+z_3}\,\abs{y_3-z_3}\leq4\abs{\lambda}$, since $y_3,z_3\in(-2,2)$.
    As in Example~\ref{ex:ball}, the restricted Hessian $\nabla^2_{\partial\X}u_{\vb{y}\vb{z}}(\vb{x})$ is the restriction of $\nabla^2u_{\vb{y}\vb{z}}(\vb{x})-(\lambda/r)\Id$ to the tangent plane, and $\abs{\lambda}/r>4\abs{\lambda}$ because $r<\tfrac14$, so it is definite.
    Hence $(c,\X)$ satisfies \textup{NC}.

    \emph{Area near the saddle.}
    We use the same planar estimate twice.
    Write $B$ for the open disc of radius $r/2$ centred at the origin and set
    \[
        A(h)=\L^2\qty(\qty{\vb{x}'\in B:0<Q(\vb{x}')\leq h}).
    \]
    For $\sqrt h<x_1<r/(2\sqrt2)$ the interval $\sqrt{x_1^2-h}<x_2<x_1$ lies in this set.
    As in Proposition~\ref{prop:sharp}, part~c, its length is at least $h/(2x_1)$.
    Hence for $0<h\leq r^4/64$,
    \[
        A(h)\geq\int_{\sqrt h}^{r/(2\sqrt2)}\frac{h}{2x_1}\,\dd x_1
        =\frac h4\log\frac{r^2}{8h}
        \geq\frac h8\log\frac1h.
    \]

    \emph{Overlap.}
    Above the region defining $A(\eps)$ both graphs lie within $\eps/2$ of the horizontal plane.
    For small $\eps$ the entire interval $\abs{x_3}\leq\eps/2$ lies in the ball and within distance $\eps$ of both graphs.
    Consequently
    \[
        \L^3\qty(\X\cap\N_{\eps}(f^{21})\cap\N_{\eps}(f^{23}))
        \geq\eps A(\eps)\geq\frac{\eps^2}{8}\log\frac1\eps,
    \]
    which violates~\ref{eq:3a}.

    \emph{The weight Hessian.}
    We can still apply Lemma~\ref{lem:movement} with the seeds fixed.
    For all nearby weights the cells have positive volume by continuity, so every bisector splits $\X$.
    Each meets the boundary in a set of zero area by Corollary~\ref{cor:slab}.
    Equality of the two outer weighted costs fixes $x_3$.
    Equality with the middle cost then fixes $Q$, whose level sets have zero planar area.
    The bisectors and the sphere have finite area in $\X$, giving property~4.
    The zero area of the intersections then gives~\ref{eq:3b} by continuity from above.

    Lower $w^2$ to $-\delta$ with $\delta>0$ and keep the other weights zero.
    On $x_3=0$ the outer costs both equal $Q/2$ and the middle cost is now $\delta$.
    Thus the face $F^{13}$ grows from the region $Q\leq0$ to the region $Q\leq2\delta$ inside the equatorial disc.

    Since $u^{13}=2x_3$ at these weights, equation~\ref{eq:motion} applied to $m^3-\mu(L^3_c)$ gives
    \[
        \pdv{\K}{w^1}{w^3}=\frac{\mu}{2}\,\H^2(F^{13}).
    \]
    The increase in this entry is at least $\mu A(2\delta)/2$ since $B$ lies in the equatorial disc.
    Its ratio to $\delta$ tends to infinity, so the Hessian is continuous but fails to be Lipschitz at zero.
\end{example}

\section{Conclusion}\label{sec:conclusion}
Under Loeper's condition, we can replace $c$-convexity by NC on domains with piecewise $\C^2$ boundary.
We still obtain the dGKL estimates for every configuration with positive cell volumes.
If we retain $c$-convexity, we can drop the boundary smoothness assumption.
In both cases Corollary~\ref{cor:c2} gives joint $\C^2$ regularity of the Kantorovich functional in the weights and seeds under the stated assumptions on the domain and density.

The compressible semi-geostrophic box shows that NC is strictly weaker than $c$-convexity.
We can check NC once for the cost and the box, independently of the evolving source density.

The same Hessian test also applies to tangencies between bisectors.
In the plane, the weak Ma--Trudinger--Wang condition is necessary for the estimates to hold for every configuration with positive cell volumes.
In dimension three and higher, the reversed strict condition makes every tangency admissible, so NC again suffices.

At the boundary, the requirement of two positive or two negative eigenvalues is sharp among tests based only on the signature of the restricted Hessian.
Contacts with the same signature can give different overlap rates.
Even when the product bound fails, the weight Hessian can remain continuous without being Lipschitz.

\begin{rmk}[Newton's method]
    Fix the seeds and a source density $\mu\in\C^{0,\alpha}(\X)$ with $0<\alpha\leq1$.
    In both cases of Corollary~\ref{cor:admissible} we expect the Hessian in the weights to be $\alpha$-H\"older continuous, uniformly when the cell masses stay bounded away from zero.

    The estimates of Section~\ref{sec:local} suggest that the area gained or lost by a moving face is at most a constant times the change in the weights, even at admissible contacts.
    On the part that persists, the H\"older continuity of the density should give the required exponent.

    If $\X$ has Lipschitz boundary and $\mu$ satisfies the Poincar\'e--Wirtinger inequality of \cite[Definition~1.3]{Kitagawa:2019}, we also expect uniform strong concavity on the subspace of weights of zero sum under the same mass bound.
    As in \cite{Kitagawa:2019}, this should give global linear convergence of the damped Newton method from positive cell masses and local convergence of order $1+\alpha$.

    For the compressible semi-geostrophic problem of Example~\ref{ex:box}, the geometry is the same at each time.
    A convergence rate uniform in time would also require estimates uniform over the evolving source densities.
\end{rmk}

\section*{Statements and Declarations}

\noindent\textbf{Funding.}
Théo Lavier is supported by the Agence Nationale de la Recherche through the project SOCOT. 

\smallskip
\noindent\textbf{Competing interests.}
The author declares no competing interests.

\smallskip
\noindent\textbf{Data availability.}
No datasets were generated or analysed during this study.

\smallskip
\noindent\textbf{AI Declaration.}
The author used AI in an editorial capacity.


\bibliographystyle{abbrv}
\bibliography{references}

\end{document}